\documentclass{colt2026}
\usepackage{times,mathtools,booktabs}
\usepackage{microtype,tikz}
\title[Optimal Oracle Complexity across All Dimensions]{Optimal Oracle Complexity across All Dimensions\\with Quadratic Work per Iteration}
\coltauthor{\Name{Mark Obozov} and \Name{Alexander Gasnikov}\Email{gasnikov@yandex.ru}\\
  \addr Innopolis AI Center, Innopolis, Russia\\
  \addr Corresponding author: Alexander Gasnikov}
\jmlrproceedings{Preprint}{Preprint}
\jmlrvolume{}\jmlrpages{}\jmlryear{2026}
\jmlrworkshop{22 December 2026}
\hypersetup{pdfauthor={Mark Obozov and Alexander Gasnikov}}
\hypersetup{pdftitle={Optimal Oracle Complexity across All Dimensions with Quadratic Work per Iteration},bookmarksnumbered=true}
\counterwithin{theorem}{section}
\begin{document}
\maketitle
\begin{abstract}
How many queries does convex minimization require when dimension and accuracy vary together?
For an $L$-smooth convex function with a minimizer within distance $D$ of the start, let
$K=D\sqrt{L/\delta}$ for target error $\delta$. We obtain matching bounds of order
$1+n\log(1+K/n)$ for one plus the minimax query count. Under $\mu$-strong convexity
with $L/\mu\ge2$, the dimension becomes $\min\{n,\sqrt{L/\mu}\}$.
A distribution on nested cubes gives the lower bounds for randomized algorithms receiving
exact values and gradients. A deterministic cutting-plane method attains these rates with
$O(n^2)$ arithmetic operations per internal iteration. We give corresponding results for
separation and Lipschitz minimization, and analyze certificates, noisy cuts and exact value queries.
For feasibility in $[-R,R]^n$ with target inradius $\varepsilon$, let $\ell=\log(R/\varepsilon)$.
For $\ell\ge C_0\log n$, we propose a deterministic lower bound of
$\Omega(n^2\ell\min\{n,\ell\})$ on scalar work plus $n$ times the query count
against a fixed separation oracle. With free preprocessing this online bound is tight.
For $\ell\ge n$, the lower bound gives a partial resolution of the Jiang--Lee--Song--Wong
conjecture in our scalar model. The randomized case remains open.
\end{abstract}
\section{Introduction}

Consider smooth convex minimization at an accuracy for which $K=D\sqrt{L/\delta}=n\log n$. The classical alternatives of acceleration and localization give bounds of order $K$
and $n\log(1+K)$, respectively. Both cost order $n\log n$ in this example. We show that
the optimal order is $n\log\log n$. The saving comes from the scale at which localization
begins to help. To describe this scale, write
\begin{equation}\label{eq:profile}
 C_b(v)=b\log(1+v/b),\qquad b>0,\quad v\ge0 .
\end{equation}
For $v\le b$ the profile lies between $v/2$ and $v$. For $v\ge b$ each doubling
of $v$ adds order $b$. This single expression describes the transition for five oracle problems.
We formalized all five pairs of matching query bounds in \href{https://github.com/krammnic/oracle-complexity-lean}{Lean~4}, allowing unrestricted computation between calls.

How much work does it take to use a separating plane? For feasibility in $[-R,R]^n$ with
target inradius $\varepsilon$, \citet[Conjecture~1.7, full version]{JLSW} predict that every
algorithm needs $\Omega(n^3\log\kappa)$ time, where $\kappa=nR/\varepsilon$.
We propose a partial resolution for deterministic algorithms when $\log(R/\varepsilon)\ge n$.
In the scalar model of Section~\ref{sec:arithmetic}, our bound applies to $T+nQ$, where
$T$ counts scalar steps and $Q$ counts oracle calls. With $Q=O(n\log\kappa)$, it applies
to $T$ alone, even for a ball with a fixed separation oracle.

\paragraph{How the bounds meet.}
A regularized determinant bounds the cost of cuts at a comparison point. For smooth objectives we lift the space by one coordinate, the proposed objective level.
A gradient either reduces a certified upper bound or gives a cut whose margin grows with
the gradient norm. A separate determinant estimate for the level coordinate pays its logarithmic
cost just once. For the lower bound, each scale of a nested cube hides $m$ signs. Smoothing
the objective can expose many signs in a single exact gradient. Random offsets keep the expected
number small, and a second accounting argument charges the inequalities learned about the
unseen terms. The two arguments lead to the same $b$ and $v$ in~\eqref{eq:profile}.

\paragraph{Relation to earlier work.}
The oracle framework goes back to \citet{NY}. Acceleration gives the dimension-independent
smooth rate \citep{Nes83}. \citet{RN} ask for a rate continuous in dimension for their
subgradient ellipsoid method. For our cutting-plane method, the Lipschitz rate changes
smoothly from linear to logarithmic growth in $(GD/\delta)^2$ around $(GD/\delta)^2=n$. Our approach builds on volumetric cutting planes \citep{Vaidya},
a hybrid logarithmic and volumetric barrier \citep{LSW}, and the fast cutting-plane
method of \citet{JLSW}. The latter reports randomized quadratic amortized work in the box model.
Here each internal iteration has a deterministic work bound.
A uniform lower bound on leverage scores during successive deletions is delicate, as discussed in \citet[Remark~4.19, revised version]{JLSZ}.
We use exact reference scores, a logarithmic penalty and a fresh test on each deletion.
For related lower bounds see \citet{DG} on parallel and randomized algorithms and \citet{DT}
on smooth strongly convex optimization.

The ordinary Lipschitz convex lower bound already follows from \citet{BGP}.
Their high-dimensional result and the scale dependence in their box construction give
the full transition after a reduction from the ball to the cube
(Appendix~\ref{app:bgp}). The reduction does not preserve smoothness or strong convexity.
We use a single family with a common quadratic part to cover those cases as well.

\section{Oracle models and results}\label{sec:models}

All unqualified norms are Euclidean, $B(x,r)$ is a closed ball, and
$\|v\|_M^2=v^\top Mv$. We use natural logarithms and $\log_+v=\max\{0,\log v\}$
for $v>0$. Class parameters are known, $n\ge1$, and algorithms and responses are measurable.

\begin{definition}[Separation]
For a convex set $S\subseteq\mathbb R^n$, a query $x$ returns membership or, for $x\notin S$,
a unit vector $a$ with $a^\top(y-x)\ge0$ for every $y\in S$. Find a point of $S$ or
correctly report that no $x_*\in B(0,D)$ satisfies $B(x_*,r)\subseteq S$, where $r>0$.
In the box version $S\subseteq[-R,R]^n$ and the center is unrestricted. A strict separating
halfspace also supplies a valid direction in this model.
\end{definition}

\begin{definition}[Minimization]
A query at $y$ gives $f(y)$ and a subgradient of a convex function $f$.
The target is $f(y)-f_*\le\delta$, where $\delta>0$ and $f_*=f(y_*)$.
A $G$-Lipschitz function has domain $B(0,D)$. A smooth function has domain
$\mathbb R^n$, $L$-Lipschitz gradient and $\|y_0-y_*\|\le D$.
Strong convexity means that $f-\mu\|\cdot\|^2/2$ is convex.
\end{definition}

Minimization is immediate if $D=0$, $G=0$ in the Lipschitz case or $L=0$ in the smooth case. Put $K=D\sqrt{L/\delta}$.

\begin{table}[htbp]
\caption{Uniform query bounds. Each row has complexity $\mathcal B=1+C_b(v)$.
The additive one covers tolerances attainable without a query.}\label{tab:profiles}
\centering
\begin{tabular}{@{}lll@{}}
\toprule
Problem and additional assumptions & $b$ & $v$\\
\midrule
Separation & $n$ & $D^2/r^2$\\
Lipschitz & $n$ & $(GD/\delta)^2$\\
Lipschitz, $0<\mu D\le G/2$ & $n$ & $\min\{(GD/\delta)^2,G^2/(\mu\delta)\}$\\
Smooth & $n$ & $K$\\
Smooth, $\mu>0$, $L/\mu\ge2$ & $\min\{n,\sqrt{L/\mu}\}$ & $K$\\
\bottomrule
\end{tabular}
\end{table}

\begin{theorem}[Upper bounds]\label{thm:upper}
For each row of Table~\ref{tab:profiles} a deterministic method uses $O(\mathcal B)$
iterations. Each takes at most one oracle call and $O(n^2)$ additional exact real
operations, including comparisons and square roots at unit cost. Total additional
work is $O(n^2\mathcal B)$, with absolute constants.
\end{theorem}
\begin{theorem}[Query lower bounds]\label{thm:lower}
Let $Q_{\max}$ be the worst-case expected query count of an algorithm succeeding with
probability at least $2/3$ on each fixed instance. For every row of Table~\ref{tab:profiles},
$1+Q_{\max}=\Omega(\mathcal B)$ even with unrestricted computation between calls.
\end{theorem}

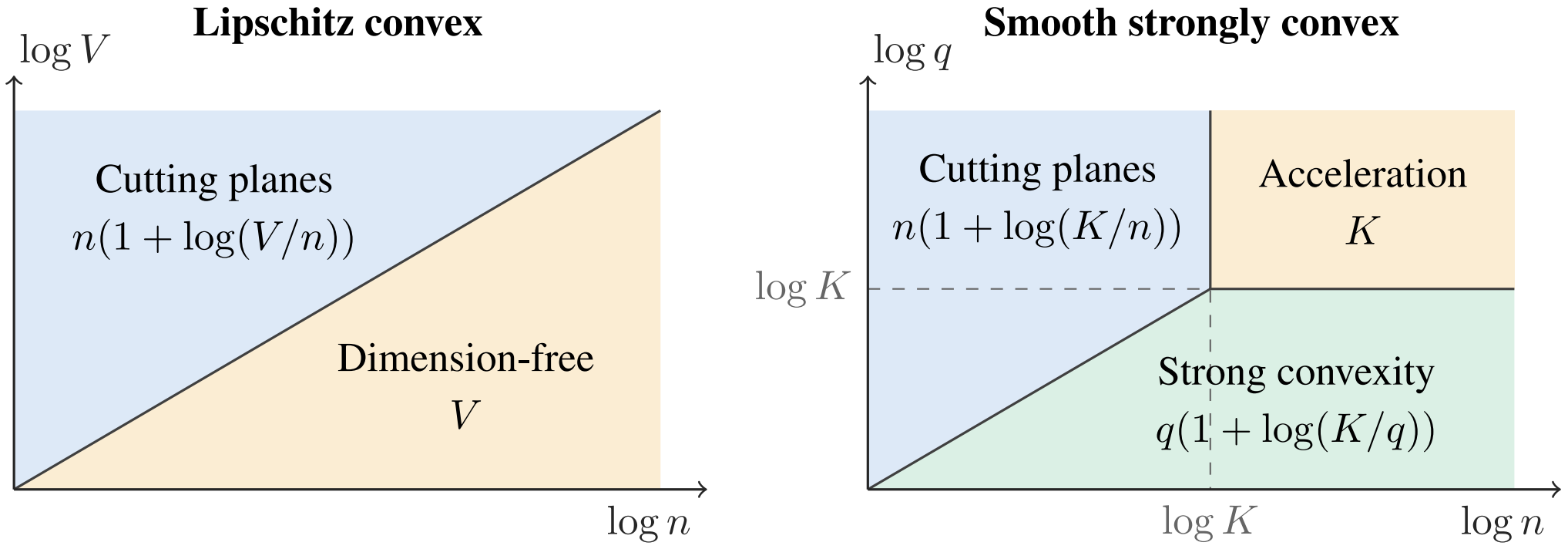
\begin{figure}[htbp]
\centering
\begin{tikzpicture}[x=1cm,y=1cm, every node/.style={font=\small},
                    axis/.style={->,black!85,semithick},
                    bound/.style={draw=black!75,semithick}]
  \definecolor{plane}{RGB}{221,233,247}
  \definecolor{free}{RGB}{251,237,211}
  \definecolor{restart}{RGB}{219,240,229}
  \begin{scope}
    \node[font=\small\bfseries] at (2.78,3.98) {Lipschitz convex};
    \fill[plane] (0,0)--(0,3.25)--(5.55,3.25)--cycle;
    \fill[free] (0,0)--(5.55,0)--(5.55,3.25)--cycle;
    \draw[bound] (0,0)--(5.55,3.25);
    \draw[axis] (0,0)--(5.95,0) node[below left] {$\log n$};
    \draw[axis] (0,0)--(0,3.55) node[above right,inner sep=1pt] {$\log V$};
    \node[align=center] at (1.72,2.38) {Cutting planes\\[2pt]$n(1+\log(V/n))$};
    \node[align=center] at (3.88,0.89) {Dimension-free\\[2pt]$V$};
  \end{scope}
  \begin{scope}[xshift=7.33cm]
    \node[font=\small\bfseries] at (2.78,3.98) {Smooth strongly convex};
    \fill[plane] (0,0)--(0,3.25)--(2.94,3.25)--(2.94,1.72)--cycle;
    \fill[free] (2.94,1.72) rectangle (5.55,3.25);
    \fill[restart] (0,0)--(2.94,1.72)--(5.55,1.72)--(5.55,0)--cycle;
    \draw[bound] (0,0)--(2.94,1.72)--(2.94,3.25);
    \draw[bound] (2.94,1.72)--(5.55,1.72);
    \draw[black!60,dashed] (0,1.72) node[left] {$\log K$}--(2.94,1.72)--(2.94,0) node[below] {$\log K$};
    \draw[axis] (0,0)--(5.95,0) node[below left] {$\log n$};
    \draw[axis] (0,0)--(0,3.55) node[above right,inner sep=1pt] {$\log q$};
    \node[align=center] at (1.46,2.47) {Cutting planes\\[2pt]$n(1+\log(K/n))$};
    \node[align=center] at (4.25,2.47) {Acceleration\\[2pt]$K$};
    \node[align=center] at (3.68,0.73) {Strong convexity\\[2pt]$q(1+\log(K/q))$};
  \end{scope}
\end{tikzpicture}
\caption{Orders of the query count in the nontrivial range, up to constants. Left,
$V=(GD/\delta)^2$ and the boundary is $V=n$. Right, $K$ is fixed and
$q=\sqrt{L/\mu}\ge\sqrt2$. The smallest of $n,q,K$ determines the regime.
The expressions agree up to constants on each boundary.}\label{fig:regimes}
\end{figure}

Figure~\ref{fig:regimes} illustrates the effect of strong convexity. If
$q=\sqrt{L/\mu}$ is smaller than $n$ and $K$, the relevant logarithm is
$\log(1+K/q)=\log(1+D\sqrt{\mu/\delta})$. If $n$ is smaller than both,
dimension limits the cost first. In the Lipschitz case curvature instead changes
the accuracy parameter at $\delta=\mu D^2$, leaving the dimension unchanged.

Two boundary cases are useful. For $1<L/\mu<2$, the smooth strongly convex order is
\[
 1+\frac{\log_+K}{\log((L+\mu)/(L-\mu))}.
\]
For $L=\mu>0$ one gradient step suffices. For a box with $0<r\le R$ the order is
$1+n\log(1+((R-r)/r)^2)$, including boxes only slightly wider than the target ball.
Appendices~\ref{app:bounded} and~\ref{app:separation} give the corresponding
lower bounds. Section~\ref{sec:arithmetic} specializes the box problem to a fixed
oracle and states the proposed arithmetic bounds.

\section{What an exact gradient reveals}\label{sec:information}

We prove the minimization part of Theorem~\ref{thm:lower}. Our distribution is finite.
All signs, offsets and tie-breaking rules are fixed before the algorithm chooses its first point.
The obstacle is that a smooth maximum can encode many coordinates in its gradient. We first
bound how many terms are needed to reproduce a reply and then account for the information
that a term conveys by failing to appear.

\subsection{A family on nested cubes}

Use the first $m\le n$ coordinates, with projection $P$ and zero padding understood.
For $s=0,\ldots,S-1$, put $r_s=r_0\,64^{-s}$, $a_s=\lambda r_s$, and draw mutually
independent uniform signs $u_{si}$ and integers $j_{si}\in\{0,\ldots,64m-1\}$. Define
\[
 b_{si}=\frac{3}{16}+\frac{j_{si}}{1024m},\quad
 c_0=0,\quad c_{s+1}=c_s-\tfrac12 r_su_s,\quad
 H_s(x)=\tfrac\mu2\|x-c_s\|^2 .
\]
Each level has $m$ private terms and $2m$ public guards once $c_s$ is known,
\begin{align*}
 h_{s,i}(x)&=H_s(x)+a_s\big[u_{si}(x_i-c_{si})+b_{si}r_s\big],\\
 h_{s,i,\pm}(x)&=H_s(x)+a_s\big[\pm(x_i-c_{si})-r_s\big].
\end{align*}
Use also the terminal term $h_*=H_S$. For weights $w_j=w_s$ at level $s$ and $w_*=0$,
maximize over the probability simplex $\Delta$ on the terms,
\begin{equation}\label{eq:smoothed}
 f(x)=\max_{p\in\Delta}\left\{\sum_jp_jh_j(x)-\frac12\sum_jw_jp_j^2\right\}.
\end{equation}
All terms share the quadratic part $\mu\|x\|^2/2$. In the smooth case set
\[
 r_0=D/\sqrt m,\qquad \lambda=(L-\mu)/(4096m),\qquad w_s=64a_s^2/(L-\mu).
\]
In the Lipschitz case take $r_0=\min\{D/\sqrt m,G/(400\mu m)\}$, omitting the
second entry for $\mu=0$, and $\lambda=G/(4r_0)$, $w_s=0$. Return the gradient of
the first maximizing term in a fixed order in this case. We choose $m$ so that
$\lambda\ge100\mu m$. In both cases $0\le w_s\le a_sr_s/(64m)$.

\paragraph{Screening.}
If $h_j<h_k-w_k$, moving a small positive mass from $j$ to $k$ shows that $p_j=0$
at any optimum. At level $s$ put $r=r_s$ and $T=\|P(x-c_s)\|_\infty$.
Since $\|c_j-c_s\|_\infty\le32r/63$ for $j>s$, every later score is bounded by
\[
 H_s(x)+\mu mr(T+r)+\tfrac{a_s}{64}(T+2r).
\]
For $T\ge2r$ a guard with score $H_s(x)+a_s(T-r)$ screens every later score.
For $T<2r$ a private score at least $H_s(x)+3a_sr/16$ does so, since
$3/100+4/64<3/16-1/64$. Such a private score also implies $f(x)\ge a_sr/8$
by using just that term. In particular these tests use no information from the future.

Conversely, inside the cube of radius $2r_{s+1}$ about $c_{s+1}$, the level-$s$
terms lie strictly below $H_S$. This gives $f(c_S)=0$ and a local representation by
at most two consecutive levels and the terminal term. Appendix~\ref{app:geometry}
proves this assertion, verifies the class constants and derives $L$-smoothness at ties.
The terminal term is used in this analysis only when needed. To answer an early query
we evaluate the original scores in~\eqref{eq:smoothed} directly.

\subsection{An adaptive disclosure bound}

\begin{lemma}\label{lem:disclosure}
Suppose $a_sr_s/8>\delta$ for $0\le s<S$. For any algorithm with success probability
$p_{\mathrm{ok}}$ and expected query count $\bar Q$, averaged over both the family and the
algorithm's tape, $p_{\mathrm{ok}}mS\le30(1+\bar Q)$.
\end{lemma}
\begin{proof}
Fix a tape. The simulator keeps a record that determines the oracle response.
At the first unfinished level let $I$ be the set of hidden coordinates. Write $\nu_0$
for the original uniform law of one pair $(u_{si},j_{si})$. Conditional on the entire record,
pairs in $I$ are independent and uniform on sets $A_i$ of original mass greater than $3/4$.
Subsequent levels are fresh. This is true initially.

\paragraph{One visit.}
For the fixed query $x$ and known center $c_s$, set
\[
 X_i=u_{si}(x_i-c_{si})+b_{si}r,\quad M=\max_{i\in I}X_i,\quad
 \omega=w_s/a_s,\qquad D_0=\{i\in I:X_i\ge M-\omega\}.
\]
Record $D_0$ and its pairs. Restrict each other support to
$A_i'=A_i\cap\{X_i<M-\omega\}$, and then disclose any pair with
$\nu_0(A_i')\le3/4$. The first group determines $M$. A fixed first record imposes
just one strict inequality on each remaining pair, so its fiber is a Cartesian product.
The second group is determined by the first record and the old supports. Revealing it
preserves the conditional law, including when some scores tie at either endpoint.

If $M\ge3r/16$, screening excludes all later levels and all still hidden private terms.
The public guards, known pairs and earlier levels determine the exact reply. Otherwise
each remaining support excludes at least one sign, since a sign agreeing with $x_i-c_{si}$
would reach the threshold. Thus the whole level is known. Continue at the same $x$,
or answer directly if all levels are finished. At a fresh level passage requires all $m$
signs to disagree, an event of probability at most $2^{-m}$. Counting a possibly partial
first level, the expected visit count is at most $1+\sum_{j\ge0}2^{-mj}\le3$.

\paragraph{Near ties and missing terms.}
For $|I|\ge2$ write $M_{-i}=\max_{j\in I\setminus\{i\}}X_j$.
Conditional on the others, $[M_{-i}-\omega,M_{-i}]$ contains at most $17$ offsets
of either sign, since their spacing is $r/(1024m)$ and $\omega\le r/(64m)$.
There are more than $96m$ remaining pairs per coordinate. There is at most one strict
winner, hence $\mathbb E|D_0|\le1+34|I|/(96m)\le2$. A singleton is immediate.

Give a disclosed pair credit one and a hidden pair credit $4(1-\nu_0(A_i))$.
Let $\Delta_i=\nu_0(A_i\setminus A_i')$ off $D_0$ and zero on $D_0$.
Off $D_0$, $M=M_{-i}$. Thus $\Delta_i$ is bounded by the conditional probability
that an independent draw from the old restricted law has score at least
$M_{-i}-\omega$. Summing expectations gives $\mathbb E\sum_i\Delta_i\le2$
by the same near-tie estimate. There is no lost mass for a singleton.
Even for forced disclosures, the increase in total credit is at most
$|D_0|+4\sum_i\Delta_i$. The expected increase per visit is at most ten.

\paragraph{Stopping.}
Test the output as one final query. An early stop in the simulation would imply
$f(x)\ge a_sr_s/8>\delta=f_*+\delta$. Thus success forces all $mS$ credits.
Condition before each reached visit and sum its nonnegative increment. The expected
increase per query is at most $30$. Monotone convergence and averaging over tapes
give the claim. With finite expected length, almost every fixed tape terminates on
every member of this finite family. Taking the maximum length over the family on
that tape justifies the same calculation on a finite tree.
\end{proof}

\subsection{From hidden signs to the dimension dependence}

Take all consecutive levels for which $a_sr_s/8>\delta$. The starting ratio
$R_0=\lambda r_0^2/(8\delta)$ decreases by a factor $4096$ per level, so
$S\ge\log_+(R_0)/\log4096$. With success at least $2/3$ per input,
Lemma~\ref{lem:disclosure} gives $mS\le45(1+Q_{\max})$.

For smooth objectives write $q=\sqrt{L/\mu}$ with $q=\infty$ when $\mu=0$.
When $\min\{K,q\}\ge2048$, choose
$m=\min\{n,\lfloor K/2048\rfloor,\lfloor q/2048\rfloor\}$, omitting the infinite entry.
Then $\lambda\ge100\mu m$ and $R_0\ge(K/m)^2/65536$.
For Lipschitz objectives put $V=\min\{(GD/\delta)^2,G^2/(\mu\delta)\}$ with the
same convention. When $V\ge65536$ choose $m=\min\{n,\lfloor V/65536\rfloor\}$.
Then
\[
 R_0=\min\left\{\frac{GD}{32\delta\sqrt m},\frac{G^2}{12800\mu\delta m}\right\}
 \ \ge\ \min\left\{\frac{\sqrt{V/m}}{32},\frac{V/m}{12800}\right\}.
\]
In either range $m$ is within absolute factors of $\min\{b,v\}$,
$R_0\ge5$ and $1+v/m\le R_0^8$. Hence $C_b(v)=O(mS)$ by using
$C_b(v)\le v$ for $v<b$ and $\log(1+v/b)\le8S\log4096$ otherwise.
The additive one covers bounded $v$. The remaining bounded-$q$ case uses nested
intervals in Appendix~\ref{app:bounded}. The separation construction in
Appendix~\ref{app:separation} completes Theorem~\ref{thm:lower}.

\section{A deterministic cutting-plane method}\label{sec:method}

The upper bound uses two matrices for the same list of cuts. The first determines how
the center moves. The second determines how much weight to put on each cut. A step
of the center changes every slack, but the second matrix changes by at most one rank.
The potential below reconciles these two choices.

\subsection{Reference slacks and the potential}

In dimension $d=n$ or $n+1$ choose a diagonal $\Lambda\succ0$ and origin $o$.
Each of the $p$ active cuts has positive slack $s_i(x)=a_i^\top x-b_i$ at the current
point. Store its insertion slack $\rho_i$ and a reference $r_i$, initially $\rho_i$.
Let $B$ and $\bar B$ have rows $a_i^\top/s_i(x)$ and $a_i^\top/r_i$, respectively.
Write
\begin{align*}
 u_i&=-\log s_i(x),\qquad l_i=-\log r_i,\qquad e_i=u_i-l_i,\\
 H&=\Lambda+B^\top B,\quad \widehat H=\Lambda+\bar B^\top\bar B,\quad
 P=\bar B\widehat H^{-1}\bar B^\top,\quad \sigma_i=P_{ii}.
\end{align*}
The log determinant $V(l)=\tfrac12\log(\det\widehat H/\det\Lambda)$ has
$\nabla V=\sigma$ and $\nabla^2V=2(\operatorname{diag}\sigma-P\circ P)$, where
$\circ$ is entrywise multiplication. These formulas follow by differentiating each
row scaling and using $dH^{-1}=-H^{-1}(dH)H^{-1}$.
Stacking $\Lambda^{1/2}$ under $\bar B$ shows that $P$ is a principal block of a
projection. Hence $0\preceq P\preceq I$, $\sum_j P_{ij}^2\le\sigma_i$, and
$\sum_i\sigma_i\le d$. Diagonal dominance gives convexity and the supporting inequality
\[
 V(l)+\sigma^\top e\le V(u)=\tfrac12\log(\det H/\det\Lambda).
\]

Let $\psi(v)=2\log\cosh(v/2)$. An affine function $\mathcal A$, initially zero,
collects tangents left by deleted rows. The potential is
\begin{equation}\label{eq:phi}
\begin{aligned}
 \Phi(x)={}&\tfrac12\|x-o\|_\Lambda^2+\mathcal R(x)+\mathcal A(x)
                 + V(l)+\sigma^\top e\\
            &-\nu\sum_i\psi(e_i)-c\sum_i\log(s_i(x)/\rho_i)-\zeta p .
\end{aligned}
\end{equation}
For separation and Lipschitz minimization use $\mathcal R=0$ and $J=H$.
For smooth objectives write $x=(z,t)$ and let $F$ be an upper bound on the value
of a candidate $y$. With positive $A,U$ define
\[
 h=F-t>0,\quad\mathcal R=\log(U/h)+A/h,\quad k=h^{-2}+2Ah^{-3},
 \qquad J=H+k e_t e_t^\top,
\]
where $e_t$ is the last coordinate vector. The constants for the analysis are
\begin{align*}
 c&=10^{-10},\quad \nu=c/4,\quad w=c^3,\quad\beta=w/100,\quad
 \zeta=w/16,\quad\xi=c^4,\\
 h_0&=\log(1.01),\quad\eta=\log(1+w),\quad\alpha=cw/10^5,\quad C=10/\alpha .
\end{align*}
The penalty $-\nu\psi$ rewards reductions in the largest discrepancy. The logarithmic
term supplies positive curvature even at rows with tiny leverage scores.

\subsection{One iteration}

Start with the empty row list and the initial center from Appendix~\ref{app:tasks}.
Maintain $\|\nabla\Phi(x)\|_{J^{-1}}\le\xi$ at the start of each iteration.
Apply the first applicable rule, breaking ties in insertion order. After every nonterminal
edit recenter using Lemma~\ref{lem:recenter}. With no rows, go directly to the third rule.

\begin{enumerate}
\item \textbf{Correct a reference.} If $\max_i|e_i|\ge h_0$, take a maximizing row $j$
and move $l_j$ by $\eta\operatorname{sign}(e_j)$. Equivalently, divide $r_j$ by
$1+w$ if $r_j>s_j$, and multiply it by $1+w$ otherwise.
\item \textbf{Delete a row.} If $\sigma_j\le\beta$ for some $j$, remove one such row.
Add to $\mathcal A$ the tangent at $x$ of $-c\log(s_j/\rho_j)-\nu\psi(e_j)$.
Its value at $y'$ is
\[
 -c\log(s_j(x)/\rho_j)-\nu\psi(e_j)
 -(c-\nu\psi'(e_j))\,a_j^\top(y'-x)/s_j(x).
\]
Only the sum of the slopes is needed by the algorithm.
\item \textbf{Take a problem step.} Terminate, decrease the cap by $wh^2/(h+A)$,
or obtain a nonzero direction $a$. In the last case append the row
\begin{equation}\label{eq:insert}
 s_{\mathrm{new}}(y')=\rho+a^\top(y'-x),\qquad
 \rho=\sqrt{a^\top\widehat H^{-1}a/w},\qquad r_{\mathrm{new}}=\rho .
\end{equation}
\end{enumerate}

Before an insertion all scores exceed $\beta$, so there are at most $1+d/\beta$
rows at all times. Corrections and deletions make no oracle call. They still consume
iterations, and the same potential pays for all three rules.

\begin{proposition}[Progress and comparison]\label{prop:progress}
Each completed iteration raises the recentered potential by at least $\alpha$.
Suppose the initial potential is nonnegative. Let $x_*$ have positive cap slack when
there is a cap and satisfy $s_i(x_*)\ge\rho_i$ on every row ever inserted.
After $N$ completed iterations,
\begin{equation}\label{eq:comparison}
 \alpha N\le \tfrac12\|x_*-o\|_\Lambda^2+\mathcal R(x_*)
   +\tfrac12\log\frac{\det H(x_*)}{\det\Lambda}+4\xi^2/c .
\end{equation}
\end{proposition}

The key to progress on a correction is the choice of a \emph{largest} discrepancy.
At distance $v$ along the correction, the derivative of $V(l)+\sigma^\top e$
is at least $-2v$ by $\sum_iP_{ji}^2\le\sigma_j$. The potential thus loses at most
$\eta^2$ in its supporting plane and gains order $\nu\eta$ in its discrepancy penalty.
A deletion preserves the two scalar penalties and their gradients at the center through
the retained tangent. At $x_*$ the tangent is nonpositive, as are the active penalties.
Appendix~\ref{app:progress} bounds the recentering loss and proves~\eqref{eq:comparison}.

\subsection{Why the margin gives the right transition}

For separation a rejected query gives an inward unit vector $a$ with $a^\top(x_*-x)\ge r$
if $B(x_*,r)\subseteq S$. With $\Lambda=\lambda I$ and
$\lambda=C/(D^2/n+r^2)$, the excess trace of $H(x_*)$ over $\Lambda$ is at most
$p/r^2$. The determinant term in~\eqref{eq:comparison} is therefore at most
$\tfrac12 C_n(D^2/r^2)+N/(2C)$. The quadratic term is at most
$\tfrac C2 C_n(D^2/r^2)$. Both estimates use the same ridge $\lambda$.
A Lipschitz objective reduces to this case via a ball of radius $\delta/(2G)$ in
the $\delta$-sublevel set.

For smooth objectives take $U=LD^2$ and $A=\delta nK/(n+K)$.
At $x=(z,t)$ query the value and gradient $g$ at
\[
 q=(1-\theta)y+\theta z,\qquad \theta=h/(h+A),\qquad
 d_0=F-f(q)+\|g\|^2/(2L).
\]
If $d_0\ge\theta h/2$, the point $q-g/L$ has value at most $F-d_0$.
Move $y$ a fraction $w\theta h/d_0$ toward it and lower $F$ by $w\theta h$.
Otherwise insert $a=(-g,1)$. Assuming $F>f_*+\delta$ throughout, the comparison
point $x_*=(y_*,f_*+\delta/2)$ stays admissible. Convexity at $q$, tested at both
$y$ and $y_*$, gives
\begin{equation}\label{eq:margin}
 a^\top(x_*-x)\ge\delta/2+h/2+\frac{\|g\|^2}{2L\theta}
 \ \ge\ \delta/2+\|g\|\sqrt{A/L}.
\end{equation}
Thus a row normalized by its slack at $x_*$ has spatial norm at most $\sqrt{L/A}$
and last component at most $2/\delta$. The spatial ridge is $\lambda=C/(D^2/n+A/L)$,
so $L/(\lambda A)=(1+K/n+(K/n)^2)/C$. Taking the determinant in two blocks
keeps the spatial cost of order $C_n(K)$ and the level cost logarithmic in $K$.
Appendix~\ref{app:tasks} gives explicit cutoffs and restarts. In particular restarting
at a fixed reduction factor can waste work when $q_\mu=\sqrt{L/\mu}$ far exceeds $n$.
Using the factor $2+(q_\mu/n)^2$ balances the number of stages against their cost.

\subsection{Worst-case work per iteration}\label{sec:work}

A reference update $\Delta\widehat H=\gamma aa^\top$ changes its inverse by
$-\gamma vv^\top/(1+\gamma a^\top v)$ for $v=\widehat H^{-1}a$.
The products $a_i^\top v$ give all diagonal score changes in $O(d^2)$ operations,
with separate rescaling of the modified row. The identities
$\psi'(e_i)=(r_i-s_i)/(r_i+s_i)$ and
$\exp|e_i|=\max\{r_i/s_i,s_i/r_i\}$ avoid evaluating transcendental functions.

During successive reference corrections we have no uniform bound comparing
$\widehat H$ to $H$. We therefore track $H$ separately. At successive requests
the persistent rows have a bounded Euclidean change in their log weights
$\log s_i^{-2}$. We maintain inverses of snapshots with dyadic periods $k=2^j$
and relative weight tolerances $1+1/(4(j+1))$. A completed parent is at most $3k$
slots old. Only $O(k^2(j+1)^4)$ weights can have drifted across the gap between
successive tolerances. Updating $r$ rows via two block inverse formulas costs
$O(d^2(1+r^{0.4}))$ using square multiplication with exponent $2.4$
\citep{CW}. Spreading this work over $k$ slots gives a convergent geometric sum
times $d^2$. The top level rebuilds every $\Theta(\sqrt d)$ slots.
Appendix~\ref{app:schedule} proves the schedule, including startup, row changes and
restarts. The output inverse is accurate within a factor two in the positive definite
order. A rank-one update adds the scalar curvature when needed. A fixed number of
gradient steps then suffices for recentering. This proves a bound on every internal
iteration. It leaves the delay between particular oracle calls unrestricted.

\section{Arithmetic lower bounds for one fixed separation map}\label{sec:arithmetic}

Specialize to a convex set in $[-R,R]^n$ and write $\varepsilon$ for the target inradius.
The oracle is now one function of the query point, returning membership or an oriented closed
halfspace containing the set and strictly excluding the query. A repeated point receives
exactly the same reply, even across different runs. Put
\[
 \ell=\log(R/\varepsilon),\quad \kappa=nR/\varepsilon,\qquad
 T=\text{scalar steps outside the oracle},\quad Q=\text{calls}.
\]
Each step reads a bounded number of words and uses a fixed finite library of bounded-arity
semialgebraic operations and tests. Only tests with boundedly many outcomes convert real
data into control or addresses. Arbitrary finite code and precomputed scalars depending on
$(n,R,\varepsilon)$ are free if independent of the oracle. Calls may pass vectors by reference.
We therefore study both $T+nQ$ and $T$ under a query budget. Section~\ref{det:model}
specifies the model in full.

\begin{table}[htbp]
\caption{Proposed arithmetic lower bounds on a ball with one fixed map. Entries give
orders inside $\Omega(\cdot)$. Randomized rows use expectations, success at least $2/3$
per input and $\ell\ge\ell_0(n)$. The right column assumes an $A_0n\log\kappa$ call
budget on every input, in expectation for randomized solvers.}\label{tab:arithmetic}
\centering
\begin{tabular}{@{}lll@{}}
\toprule
Solver & $T+nQ$, unrestricted calls & $T$, budgeted calls\\
\midrule
Deterministic, $\ell\ge C_0\log n$ & $n^2\ell\min\{n,\ell\}$ & $n^2\ell\min\{n,\ell\}$\\[2pt]
Randomized & $n^{7/3}\ell/(\log n)^{4/3}$ & $n^{5/2}\ell/\log n$\\[2pt]
At least half on $m$ tapes & $n^3\ell/\log(2mn)$ & $n^3\ell/\log(2m)$\\
\bottomrule
\end{tabular}
\end{table}

The claims in Table~\ref{tab:arithmetic} are for all sufficiently large $n$. The last row
requires $m\le\exp(d^{3/4})$, $d=2\lfloor n/4\rfloor$. A tape represents the randomness
of the whole computation. The constants can depend on the scalar model and, in the last
column, on the fixed budget constant $A_0$. Different inputs may witness different columns.
The threshold $\ell_0(n)$ in the randomized results is nonquantitative. In particular
one cannot substitute $\ell=n$ into those results. We give the proposed proofs separately
in Appendices~\ref{app:det} and~\ref{app:rand}. Theorems~\ref{thm:upper}
and~\ref{thm:lower} are independent of these arguments.

\subsection{Precision and the deterministic bound}

For $\ell\ge C_0\log n$, the box specialization following Theorem~\ref{thm:lower} has order $n\ell$.
When $\ell\ge n$, Theorem~\ref{thm:upper} uses $O(n^3\ell)$ work and the proposed
deterministic lower bound matches it. This is the cubic regime of
\citet[Conjecture~1.7, full version]{JLSW} for this model.
For $C_0\log n\le\ell\le n$ the proposed optimum is $n^2\ell^2$. The improvement
uses preprocessing. A decision tree stores a rounded centroid at each node and branches on
a rounded separator. With $O(\log\kappa)$ comparisons per coordinate the surviving body
still contains a ball of radius $\varepsilon/2$ whenever the instance contains an
$\varepsilon$-ball. At higher precision a precomputed change of coordinates reduces the
cost of describing the direction, with a matrix--vector product at each node
(Theorem~\ref{det:upper}). The tree can be exponentially large.

For example, at $\ell=\sqrt n$ the optimal query order is $n^{3/2}$. The uniform
cutting-plane bound gives $O(n^{7/2})$ scalar work, whereas a precomputed tree uses
$O(n^3)$ online work. At $\ell=n$ both methods have order $n^4$ as an upper bound.
The proposed lower bound for $T+nQ$ transfers to $T$ in both examples since a
budget $Q=O(n\log\kappa)$ makes $nQ$ lower order.

The range of precisions matters even without preprocessing. If $B(z,\varepsilon)$ is
feasible, an update $x\gets x+\varepsilon a$ with a unit inward normal decreases squared
distance to $z$ by at least $\varepsilon^2$. Starting at zero, at most
$n(R/\varepsilon-1)^2$ rejections are possible under this hypothesis. For
$R/\varepsilon=1+\sqrt{\log n}$ this gives $O(n\log n)$ calls and $O(n^2\log n)$
work. A uniform cubic lower bound over all diverging ratios would therefore be false.

\paragraph{One volume loss for a block of queries.}
After scaling $R$ to one, place the possible centers on the graph $(z,Mz,0)$ of a
$d\times d$ matrix. A normal $(-M^\top b,b,0)$ is perpendicular to this graph.
Perturbing its first block by $\Delta$ restricts the center through a single scalar product
$\Delta^\top z$. The key claim, Lemma~\ref{det:block}, keeps many candidate centers
while rejecting queries for $q=\Theta(\min\{d,\ell\})$ calls or $dq$ scalar steps.
Trial replies are replayed with one shared perturbation. If no replay works, many trials
with the same discrete computation determine too many coordinates of $M^\top b$ too
accurately. The path uses only $O(dq)$ old real scalars, even if a large table is available.

To see the dimension count, take $d/2$ trials on this same path and let $B$ collect
their $b$ vectors as columns. Vary only the first block of the normal in a coordinate
subspace of dimension $d/2$. Failure to replay confines each resulting component to
a small neighborhood in those coordinates. A nondegenerate critical point on the
component supplies a polynomial witness. The same $h\le d^2/16$ old parameters and
a common $d/2$-dimensional perturbation of the critical-point equations suffice in all
trials. For full-rank $B$, the equations $UB=-W$ for a matrix $U$ close to $M^\top$
and the reconstructed normals $W$ therefore save at least
\[
  (d/2)^2-h-d/2\ \ge\ d^2/8
\]
dimensions for large $d$. This is the codimension in~\eqref{det:codim}. The grid
estimate~\eqref{det:tube} controls the volume near these witnesses uniformly over the
old data. An independent parameter list for each trial would lose this saving.

For the resulting $M$, a centroid cut with a small shift preserves a constant fraction
of possible centers. After $\Theta(d\ell)$ blocks we select one ball and extend the table
on all fresh points. This accounts for both factors in $n^2\ell\min\{n,\ell\}$.

\subsection{Why randomization needs another construction}

A hard transcript for each tape separately may give inconsistent answers to the same point.
Theorem~\ref{rand:arbitrary} draws all answers in advance. The center is a sum of independent
digits on $\Theta(\ell)$ geometric scales. Each scale has $\Theta(d)$ tests, and an
informative normal has first block $-M^\top b+\eta g$ for a fresh Gaussian $g$ and
$\eta=\varepsilon^{1/4}$ after scaling. A table of random thresholds indexed by rounded
directions makes a return to a previous test consistent. The information estimate must
charge these returns, since a solver may probe an old cut after learning later digits.

For a budget of $N$ weighted visits to a scale, the private comparisons convey
$O(N\gamma^2\log^2 d)$ nats about the residual digits. To keep this small compared to
the squared projection threshold of order $\gamma^{-2}$ we take
$\gamma^2\asymp1/(\sqrt N\log d)$. Lemma~\ref{rand:rank} shows how a short scalar
computation limits the dimension of the Gaussian measurements available as $\eta\to0$.
For a path using $h$ old parameters, the limiting polynomials depend, for almost every
$b$, on at most $h/(d-1)$ linear measurements of $g$. New measurement directions
can be chosen adaptively. After each choice the unmeasured orthogonal complement
remains Gaussian. Thus a direction computed too quickly is unlikely to have the large
projection needed for passage. Appendix~\ref{rand:reduce} bounds the number of older
scales that enter the calculation at a prescribed error probability.

Passing a typical test then costs order $d^2\gamma^2$ steps or order
$d\gamma^2/\log d$ further calls. Taking $N$ of order $d$ under a query budget, or
$(d/\log d)^{4/3}$ without one, yields the two randomized bounds
via~\eqref{rand:charge}. For a concentrated tape distribution, Theorem~\ref{rand:finite}
instead simulates the selected programs against a common table and commits their proposed
replies jointly. This reduces the loss to a logarithm in $m$ under the query budget.
A simpler consequence applies already for $\ell\ge C_0\log n$. If $m$ tapes carry
at least half the mass and $m\le\lfloor d\ell/64\rfloor/2$, successive simulations
give $\mathbb E[T+nQ]=\Omega(n^2\ell\min\{n,\ell\}/m)$
(Corollary~\ref{det:finite}).

\section{Certificates, extensions and limitations}\label{sec:extensions}

The center satisfies a dual averaging equation whose weights also certify a lower bound on $f_*$.
For a Lipschitz objective, an active row has weight
$\pi_i=(\sigma_i+c-\nu\psi'(e_i))/s_i$. Deletion freezes the contribution of the
penalty tangent. Normalizing the objective weights by $\|g_i\|$ and accounting for
domain cuts gives an accuracy certificate for a convex combination of past queries
(Proposition~\ref{ext:certificate}). We do not know whether this certificate falls
below $\delta$ within the query bound. For Lipschitz minimization, Theorem~\ref{thm:upper}
guarantees the accuracy of the best query.

\paragraph{Oracle errors.}
Suppose every reported supporting inequality on the ball has additive error $\tau$
and each value has error at most $\tau_f$. The same iteration budget gives error
$\delta+\tau+2\tau_f$ for the point with the smallest recorded value.
The full sublevel ball survives whenever all calls are worse than $\delta+\tau$.
For conditionally independent light-tailed samples of noise scale $\sigma$,
Corollary~\ref{ext:batch} gives the same order of sequential rounds with batches of
order $1+(\sigma D/\delta)^2\log(2T/\rho)$ for failure probability $\rho$ and
iteration budget $T$. Selecting the best query still needs sufficiently accurate values.

For smooth objectives the extrapolation factor $A/h$ multiplies the model error.
Propositions~\ref{ext:general} and~\ref{ext:smooth-error} give the general iteration cost
$O(1+C_n(LD^2/A)+A/\delta+\log K)$ and the condition on the error at each cut.
With exact function values the method can choose finite differences adaptively and test
the descent point directly. Proposition~\ref{ext:values} recovers the smooth iteration
counts with at most $n+2$ values per iteration.

\paragraph{Numerical behavior.}
The long-step implementation illustrates both the benefit and the limits of localization.
On a quadratic with $n=100$ and $K=10^6$ it used $1{,}545$ gradient calls, compared
with $35{,}435$ for the fast gradient method. On the high-dimensional test with
$n=2{,}000$ and $K=1{,}414$, the counts were $722$ and $678$, respectively.
On the maximum of affine functions the certified gap stalled near $2.5\cdot10^{-5}$
while the true gap reached $10^{-6}$. The experiments use different constants and
a different inverse update from the algorithm analyzed in Section~\ref{sec:method}.

\paragraph{What remains open.}
The short steps used in the proof have very large absolute constants.
Appendix~\ref{app:experiments} examines a long-step implementation and separate
tests of the local inequalities. The estimates concern exact arithmetic. Bit complexity, the optimal work of
a uniform solver charged for preprocessing at intermediate precision, and a cubic
lower bound with unrestricted randomness remain open.

\paragraph{Use of AI.}
AI assisted with the proofs and editing of the manuscript.

\clearpage
\pdfbookmark[1]{References}{paper-bibliography}

\clearpage
\appendix
\section{Further details of the query lower bounds}\label{app:lower}

\subsection{Locality and smoothness of the nested cubes}\label{app:geometry}

We verify the assumptions used in Section~\ref{sec:information}. We may set $y_0=0$
by translation in the smooth problem. The center increments give
$\|c_S\|\le (32/63)\sqrt m\,r_0<D$ in the nontrivial range.
Subtracting the common quadratic $\mu\|x\|^2/2$ from~\eqref{eq:smoothed} leaves
a supremum of affine functions. In the Lipschitz case,
$\|\nabla h_j(x)\|\le\mu(D+\|c_s\|)+G/4\le G$ on the domain, since
$\mu D\le G/2$ and $\mu\|c_s\|\le G/400$ for $\mu>0$. The terminal term
obeys the same estimate.

\paragraph{Excluding remote levels.}
Fix $s$ and abbreviate $a=a_s$, $r=r_s$, $T=\|P(x-c_s)\|_\infty$.
For $j>s$, expansion gives
\[
 H_j(x)-H_s(x)
 =-\mu\langle x-c_s,c_j-c_s\rangle+\tfrac\mu2\|c_j-c_s\|^2
 \le\mu mr(T+r).
\]
The remaining linear part of any later term is at most $a(T+2r)/64$,
which proves the upper bound used for screening. The test for $T\ge2r$ follows from
$(t+1)/100+(t+2)/64<t-1-1/64$ for $t=T/r\ge2$.
If $\|P(x-c_{s+1})\|_\infty\le r/32$, every level-$s$ linear part is at most
$(-1/2+1/32+1/4)ar=-7ar/32$. In this case $H_s-H_S\le2\mu mr^2\le ar/50$.
All the level-$s$ terms are therefore strictly below $H_S$, whose weight is zero.
In particular $c_S$ satisfies each such test. Hence $f(c_S)=0$ and $f\ge H_S\ge0$.

At any $x$ take the first index $s<S$ with $\|P(x-c_s)\|_\infty\ge2r_s$,
or $s=S$ if none exists. The earlier-level test excludes all levels up to $s-2$
and the guard at $s$, if present, excludes all later levels. All exclusions are strict
and persist near $x$. Even if a guard excludes the terminal term, including it in the
local formula changes nothing. This proves the claimed two-level description.

\paragraph{Differentiability including ties.}
In the smooth case eliminate $p_*$ and subtract $H_S$. The remaining variables are
nonnegative with sum at most one. The slopes of the resulting affine scores at stage
$s$ are $v_j=\pm a_se_i+\mu(c_S-c_s)$. The penalized maximizer is unique by strict
concavity and continuous by compactness. Comparing its objective at $x$ and $y$
using first one maximizer and then the other proves
$\nabla(f-H_S)(x)=\sum_j p_j(x)v_j$. For any unit vector $u$,
\[
 \sum_{j\text{ at }s}(u^\top v_j)^2
 \le6a_s^2+6\mu^2m^2r_s^2\le7a_s^2.
\]
Write $V$ for the matrix of slope columns over the two local levels and
$W=\operatorname{diag}(w_j)$ on those indices. Adding the two first-order optimality
inequalities for $\Delta p=p(x)-p(y)$ gives
\[
 \|W^{1/2}\Delta p\|^2\le\langle V\Delta p,x-y\rangle .
\]
Thus $\|V\Delta p\|\le\|VW^{-1/2}\|^2\|x-y\|$, and the squared operator norm
is at most $14(L-\mu)/64$. A segment is compact, so it admits a finite subdivision
into these neighborhoods. Sum the local bounds and restore $H_S$ to obtain the
global $L$-Lipschitz gradient. Unused coordinates add exactly
$\mu\|x_{m+1:n}\|^2/2$, independent of the hidden choices.

\subsection{The ordinary Lipschitz bound from previous work}\label{app:bgp}

Let $\epsilon_0=\delta/(GD)$ and rescale to the Euclidean unit ball.
For $\epsilon_0\ge n^{-1/2}$ in the nontrivial range,
\citet[Theorem~VI.3, $p=2$]{BGP} gives order $\epsilon_0^{-2}$
as a lower bound. Their Proposition~V.5 contains the small-scale dependence for a
single-coordinate oracle. We spell out how their Theorem~VI.5 for arbitrary local
oracles on a box handles ball queries that fall outside that box.

Set $R_0=1/\sqrt n$. For a convex $1$-Lipschitz function $g$ in the maximum
norm on $[-R_0,R_0]^n$, query $g(0)$ once. Define on the unit ball
\[
 t(x)=\max\{1,\|x\|_\infty/R_0\},\qquad z=x/t(x),\qquad
 F(x)=t(x)\big(g(z)-g(0)+2R_0\big).
\]
Choose a supporting slope $p$ at $z$ with $\|p\|_1\le1$. Such slopes exist on the
boundary by taking limits of interior slopes and can be selected from the local germ.
The number $a=g(z)-g(0)+2R_0-p^\top z$ lies in $[0,2R_0]$ by Lipschitzness
and the supporting inequality at zero. For every $y$, $F(y)\ge p^\top y+a t(y)$
with equality at $x$. These supports prove convexity and give subgradients $p+au$
for $u\in\partial t(x)$ of Euclidean norm at most three. Since $g(z)-g(0)+2R_0$
is positive, moving $x$ to $z$ can only decrease $F$. Thus an $\epsilon_0$-solution
for $F/3$ gives a $3\epsilon_0$-solution for $g$ at one local box query per ball call.

The box result supplies $\Omega(n\log(1/(3\epsilon_0\sqrt n)))$ when
$\epsilon_0\sqrt n$ is sufficiently small. Monotonicity gives $\Omega(n)$ in
the intervening constant-width range in $\epsilon_0\sqrt n$. The one extra query
and bounded accuracy ratios are covered by the additive one. This proves the ordinary
Lipschitz order in Table~\ref{tab:profiles} independently of the nested cubes.

\subsection{Bounded condition numbers and nearly equal curvatures}\label{app:bounded}

For $1<q=\sqrt{L/\mu}<2048$ put
$a=(L+\mu)/2$, $\varrho=(L-\mu)/(L+\mu)$ and $\tau=\varrho/256$.
Start with $ax^2/2$ on the line. In a current interval of radius $r$ about $c$
on which the old function equals $a(x-c)^2/2$ plus a constant, add
\[
 -u a\tau r^2\psi_0((x-c)/r),\qquad \psi_0(t)=t\chi(|t|),
\]
where $u$ is a fresh fair sign. Take $\chi(s)=1$ up to $1/2$, zero from $1$
onwards and $1-3v^2+2v^3$ in between, with $v=2s-1$. On the transition
intervals $|\chi'|\le3$ and $|\chi''|\le24$. The derivative of $\psi_0$ is
continuous at the junctions and has Lipschitz constant at most $30$.
The perturbation only modifies a region of curvature $a$ and
$30a\tau<a\varrho=(L-\mu)/2$, so the derivative retains slopes in $[\mu,L]$.
In the quadratic core the new minimizer is $c+u\tau r$. The next interval has
this center and radius $\tau r/2$, wholly inside that core. Begin at zero with
radius $D$ and add $a\|x_{2:n}\|^2/2$ for the unused coordinates.

Reveal the sign of a level only when a query enters its interval. The two possible
children are disjoint, so reaching a child conditional on a fresh sign has probability
at most $1/2$. Each query therefore reveals at most two new signs in expectation.
For $S$ stages with $D(\tau/2)^S>\sqrt{2\delta/\mu}$, strong convexity forces a
successful output inside the last interval. Its output test discloses all $S$ signs.
One may take
\[
 S=\max\{0,\lceil\log(K/(\sqrt2 q))/\log(512/\varrho)\rceil-1\}.
\]
Thus $1+Q_{\max}=\Omega(1+S)$, of order at least
$1+\log_+K/\log(1/\varrho)$ uniformly for $1<q<2048$. Here $q$ is bounded
and $\log(1/\varrho)$ is bounded away from zero. When $q\ge\sqrt2$ this
agrees up to absolute factors with the last row of Table~\ref{tab:profiles}
in the bounded-$q$ range. For $1<L/\mu<2$, gradient descent with step
$2/(L+\mu)$ contracts distance by $\varrho$
\citep[Theorem~3.1]{THG}. The gap is bounded by $L/2$ times squared distance,
giving the matching upper bound. When $L=\mu$ the two quadratic bounds coincide
and $y-\nabla f(y)/L$ is a minimizer.

\subsection{Separation and the containing box}\label{app:separation}

Put $V=D^2/r^2$. For $V\ge64$ take $m=\min\{n,\lfloor V/64\rfloor\}$ and
$A=D/\sqrt m$. In each active coordinate start with $[-A,A]$. While an interval
has radius $a\ge4r$, retain the leftmost or rightmost quarter according to a fresh
fair bit. The final midpoints, padded by zeros, give a center of norm at most $D$.
The feasible set is the closed ball of radius $r$ at that center.

Inspect bits in fixed order. At each bit predict the child on the query's side of
the current midpoint, using a fixed convention for equality. On the first mismatch
the center's coordinate is at distance at least $a/2\ge2r$ from the query.
Return the corresponding inward coordinate direction. Even a strict halfspace with
offset $r/2$ from the query is valid. If there is no mismatch, use ordinary membership
or separation for the actual ball. This defines a fixed map. A simulator can reveal all
inspected bits. At each fresh bit the chance of agreement is $1/2$, so the expected
number revealed per call is at most two. A successful output passes every test.
Including its query gives $1+Q_{\max}=\Omega(m\log(A/r))$. If $V/64<n$ this
is order $V$ since $m\asymp V$ and $A/r$ is bounded above and below by constants
greater than one. Otherwise $m=n$ and $\log(A/r)=\tfrac12\log(V/n)$.
Bounded $V$ is covered by the additive one.

For $S\subseteq[-R,R]^n$ set $a=(R-r)/r$. When $a\ge4$ use all $n$ coordinates
with $A=R-r$. For $0<a<4$, form disjoint blocks of $k=\lceil4/a^2\rceil$
coordinates. In each block put the same independent sign times $R-r$ in every
center coordinate. The projection on the normalized all-ones vector in this block
is $\pm\sqrt k(R-r)$ of magnitude at least $2r$. The same first-mismatch test
on blocks gives a bound of order $\lfloor n/k\rfloor$ up to the additive one.
Since $k\le20/a^2$ and $\log(1+a^2)\le a^2$, this suffices. For $a=0$ test zero.
The upper bound follows by taking $D=\sqrt n(R-r)$, since the center of any
admissible ball has coordinates in $[-R+r,R-r]$. All hidden choices are independent
of the solver's tape, as required for the fixed-instance success criterion.

\section{Progress of the potential}\label{app:progress}

\subsection{The four edits at a fixed point}

Write $\Phi_+$ and $J_+$ for the updated potential and metric at the old center $x$.
For any subcollection of the current rows, $\|B^\top v\|_{J^{-1}}\le\|v\|$ since
$B^\top B\preceq J$. The same inequality holds after an edit with the new rows and metric.

\begin{lemma}[Value and gradient at an edit]\label{lem:edit}
For a reference correction, insertion, deletion and cap decrease, respectively, the
gains $\Phi_+(x)-\Phi(x)$ are at least
\[
 cw/10^4,\qquad w/3,\qquad w/25,\qquad w .
\]
The corresponding upper bounds on
$\|\nabla\Phi_+(x)-\nabla\Phi(x)\|_{J_+^{-1}}$ are
$3w$, $3c\sqrt w$, $2\beta$ and $2w$.
\end{lemma}

\begin{proof}
\textbf{Reference correction.}
Let $q=\operatorname{sign}(e_j)$ and move $l_j$ by $qv$ for $0\le v\le\eta$.
Along this path,
\[
 \frac{d}{dv}\big[V(l(v))+\sigma(l(v))^\top e(v)\big]
 =2q\left(\sigma_j(v)e_j(v)-\sum_iP_{ji}(v)^2e_i(v)\right)\ge-2v .
\]
Indeed $qe_j(v)=|e_j(0)|-v$, $qe_i(v)\le |e_j(0)|$ for all $i$ and
$\sum_iP_{ji}(v)^2\le\sigma_j(v)\le1$. The integrated loss is at most $\eta^2$.
The discrepancy penalty gains at least
$\nu\eta\tanh((h_0-\eta)/2)$. Since $\eta\ge w/2$ and the hyperbolic tangent
exceeds $0.004$, the net gain is at least $cw/10^4$.
The Schur product theorem gives $P\circ P\succeq0$, so
$0\preceq\nabla^2V\preceq2I$. It follows that $\|\Delta\sigma\|\le2\eta$.
As $|\psi''|\le1/2$ and $J_+=J$, the gradient changes by at most $3w$ in dual norm.

\paragraph{Insertion.}
Put $b=a/\rho$. Equation~\eqref{eq:insert} gives $b^\top\widehat H^{-1}b=w$.
The determinant gain in $V$ is $\tfrac12\log(1+w)$. Each old score decreases,
and the decreases sum to $\|\bar B\widehat H^{-1}b\|^2/(1+w)\le w/(1+w)$ by
the rank-one inverse formula. The old errors are smaller than $h_0$ in magnitude,
and the new error is zero. The gain is at least
$\tfrac12\log(1+w)-h_0w-\zeta\ge w/3$. The old rows change the gradient by at
most $w$ in the new dual norm. Since $J_+\succeq J\succeq e^{-2h_0}\widehat H$,
$\|b\|_{J_+^{-1}}\le1.01\sqrt w$. The new coefficient is $c+w/(1+w)$, hence
the total gradient change is at most $3c\sqrt w$.

\paragraph{Deletion.}
Put $s=\sigma_j\le\beta$. The determinant contribution changes by
$\tfrac12\log(1-s)$. The surviving scores increase by a total
$\sum_{i\ne j}P_{ij}^2/(1-s)\le s$. Retaining the tangent preserves the two scalar
penalties and their derivatives at $x$. Dropping $\sigma_je_j$ and changing the
surviving scores therefore gives gain at least
$\zeta+\tfrac12\log(1-s)-2h_0s\ge w/25$. For $b=a_j/s_j(x)$ the reference
comparison gives $b^\top J^{-1}b\le1.01^4s$, whence $J_+\succeq(1-2s)J$.
The gradient change in the new dual norm is at most $s+s\|b\|_{J_+^{-1}}\le2s$.

\paragraph{Cap decrease.}
Write $\Delta=wh^2/(h+A)\le wh$. At fixed $t$, decreasing $F$ by $\Delta$
raises $\mathcal R$ by at least $(h^{-1}+Ah^{-2})\Delta=w$ and increases $J$.
The scalar gradient changes by at most $\Delta k_+$ in absolute value. Its new
dual norm is at most $\Delta\sqrt{k_+}\le2w$ using
$k_+\le(1-w)^{-3}k$ and $h^2\sqrt k\le h+A$.
\end{proof}

\subsection{Recentering in a fixed metric}

Holding the reference data fixed gives the derivatives
\begin{align*}
 \nabla\Phi&=\Lambda(x-o)+\nabla\mathcal R+\nabla\mathcal A
     -B^\top\big(\sigma+c\mathbf1-\nu\psi'(e)\big),\\
 \nabla^2\Phi&=\Lambda+\nabla^2\mathcal R+
 B^\top\operatorname{diag}\big(\sigma+c\mathbf1-\nu(\psi'(e)+\psi''(e))\big)B .
\end{align*}
Here $|\psi'|\le1$ and $0\le\psi''\le1/2$. Consequently all row coefficients
in the Hessian are in $[c/2,2]$, even with a score replaced by zero. This last
case proves convexity of the penalty whose tangent is retained on deletion.

Immediately after an edit take $\tfrac12 J_+\preceq M\preceq2J_+$ and hold
$M$ fixed. In $\|y-x\|_{J_+}\le0.01$ each slack changes relatively by at most
$0.01$, as does $h$ since $k\ge h^{-2}$. The formula for $k$ and the row bounds give
\begin{equation}\label{eq:local}
 \tfrac12J_+\preceq J(y)\preceq2J_+,\qquad
 (c/8)M\preceq\nabla^2\Phi_+(y)\preceq8M .
\end{equation}

\begin{lemma}[Recentering]\label{lem:recenter}
If $\|\nabla\Phi(x)\|_{J^{-1}}\le\xi$ before an edit, a fixed number of steps
\[
 y_{j+1}=y_j-\tfrac18 M^{-1}\nabla\Phi_+(y_j),\qquad y_0=x,
\]
restores the same bound in the updated metric. The final point $x_+$ satisfies
$\|x_+-x\|_{J_+}<0.001$ and $\Phi_+(x_+)-\Phi(x)\ge\alpha$.
\end{lemma}

\begin{proof}
Let $g_j=\|\nabla\Phi_+(y_j)\|_{M^{-1}}$. The old bound, the comparisons between
the two metrics and Lemma~\ref{lem:edit} give $g_0\le10c\sqrt w$ on insertion
and $g_0\le10w$ otherwise. On a segment inside the local ball, the gradient in
coordinates scaled by $M^{1/2}$ is multiplied by $I$ minus one eighth of an
averaged scaled Hessian. Its eigenvalues before this subtraction lie in $[c/8,8]$,
so $g_{j+1}\le(1-c/64)g_j$. The sum of the step lengths in $M$-norm is bounded by
$8g_0/c$. The corresponding $J_+$-length is at most $80\sqrt{2w}<0.001$.
This also bounds each proposed partial path including the next step before using
contraction on that step. Induction therefore justifies~\eqref{eq:local} throughout.

Choose a fixed integer $N_{\mathrm{in}}$ such that
$20c\sqrt w(1-c/64)^{N_{\mathrm{in}}}\le\xi$. Then $x_+=y_{N_{\mathrm{in}}}$ has
updated dual gradient norm at most $2g_{N_{\mathrm{in}}}\le\xi$.
By convexity the loss in value is at most $8g_0^2/c$. This is bounded by $800cw$
on insertion and $800c^2w$ otherwise. Subtracting these losses from the four
fixed-point gains gives at least $\alpha=cw/10^5$ in every case.
\end{proof}

\paragraph{Proof of Proposition~\ref{prop:progress}.}
Apply the same lower Hessian estimate with $M=J(x)$ at a centered point.
For $u=\|y-x\|_{J(x)}\le0.01$ we obtain
$\Phi(y)-\Phi(x)\ge-\xi u+cu^2/16$. This is positive on the boundary of the
ball. By convexity no farther admissible point can have a smaller value than
$\Phi(x)$. The minimum of the quadratic gives $\Phi(x)\le\Phi(x_*)+4\xi^2/c$.
At $x_*$ every deleted tangent is nonpositive by convexity and the insertion
inequalities. The active penalties and $-\zeta p$ are also nonpositive.
Apply the supporting inequality for $V$ and sum Lemma~\ref{lem:recenter} over
the run to obtain~\eqref{eq:comparison}. \hfill$\square$

\section{Initialization, iteration budgets and restarts}\label{app:tasks}

\subsection{Separation and Lipschitz minimization}

Suppose there is a feasible $B(x_*,r)$ with $\|x_*\|\le D$. For $D\le r$ one
test of zero suffices. Otherwise start at $o=x=0$, with $\mathcal R=0$ and
$\Lambda=\lambda I$ for $\lambda=C/(D^2/n+r^2)$. The potential and its gradient
vanish initially. At a problem step test $x$ and accept any feasible point.
On rejection the returned direction $a$ satisfies $a^\top(x_*-x)\ge r$ by testing
$x_*-ra$. Insert this row by~\eqref{eq:insert}. Thus each comparison slack
is at least $\rho_i+r$.

Write $V_0=D^2/r^2$. The quadratic cost satisfies
$\lambda D^2=CnV_0/(n+V_0)\le C\,C_n(V_0)$ by $\log(1+t)\ge t/(1+t)$.
For $p\le N$ active rows the trace of $H(x_*)-\Lambda$ is at most $p/r^2$.
The arithmetic-geometric mean inequality for eigenvalues gives
\begin{align*}
 \tfrac12\log\frac{\det H(x_*)}{\det\Lambda}
 &\le \frac n2\log\left(1+\frac{p}{Cn}(1+V_0/n)\right)\\
 &\le\tfrac12 C_n(V_0)+N/(2C).
\end{align*}
The second line uses $1+u(1+v)\le(1+u)(1+v)$.
Equation~\eqref{eq:comparison} yields
$\alpha N\le (C+1)C_n(V_0)/2+N/(2C)+4\xi^2/c$.
Exceeding this bound certifies that the required ball cannot exist.

For a convex $G$-Lipschitz function on $B(0,D)$ return zero if $\delta\ge GD$.
Otherwise take $r=\delta/(2G)$ and $x_*=(1-r/D)y_*$. Every point of
$B(x_*,r)$ lies in the domain and within $2r$ of $y_*$, so has value at most
$f_*+\delta$. Outside the domain use $a=-x/\|x\|$ without calling the oracle.
Inside, save the best value and insert $a=-g/\|g\|$, stopping on $g=0$.
If every query is worse than $f_*+\delta$, the subgradient inequality preserves
the entire ball. This contradicts the separation bound at the cutoff. Return the
best query. We used only the direction of a boundary subgradient. The factor four
in $D^2/r^2=4(GD/\delta)^2$ is harmless since $\log(1+4u)\le4\log(1+u)$.

\subsection{The lifted smooth problem}\label{app:smooth}

Put $U=LD^2$. If $\delta\ge U/2$ return $y_0$. Otherwise set
\[
 K=\sqrt{U/\delta},\quad m_0=\frac{nK}{n+K},\quad A=m_0\delta,\quad
 \lambda=\frac{C}{D^2/n+A/L},\qquad \Lambda=\operatorname{diag}(\lambda I_n,U^{-2}).
\]
Initialize $y=y_0$, $F=F_0=f(y_0)$ by one call, $x=(y_0,F_0-U)$ and
$o=(y_0,F_0+A)$. The scalar quadratic derivative cancels
$\partial_t\mathcal R=1/U+A/U^2$. The initial point is exactly centered with
nonnegative potential.

At each problem step use the query $q$ of Section~\ref{sec:method}.
Smoothness gives $f(q-g/L)\le F-d_0$. On a cap change the mixing fraction is
$w\theta h/d_0\le2w$, so convexity preserves $f(y)\le F$ for the updated
candidate and cap. Suppose the last cap exceeds $f_*+\delta$. All earlier caps do
as well. Write $x_*=(y_*,f_*+\delta/2)$. Since $z-q=(1-\theta)(q-y)/\theta$,
the supporting inequalities at $q$ give
\begin{align*}
 g^\top(z-y_*)+f_*-t
 &\ge f(q)-t+\frac{1-\theta}{\theta}(f(q)-F)\\
 &= h+\frac{1}{\theta}\left(\frac{\|g\|^2}{2L}-d_0\right).
\end{align*}
At a cut $d_0<\theta h/2$ and $h/\theta=h+A\ge A$, proving~\eqref{eq:margin}.

At the comparison point $F-t_*\ge\delta/2$, $A\le U$ and
$|t_*-(F_0+A)|\le2U$. Thus
\[
 \mathcal R(x_*)\le\log(2K^2)+2m_0,\qquad
 \tfrac12\|x_*-o\|_\Lambda^2\le\tfrac12\lambda D^2+2 .
\]
For $v=K/n$ we have
\[
 \lambda D^2=\frac{CK^2}{K^2/n+m_0}\le2C\min\{n,K\},
 \qquad \frac L{\lambda A}=\frac{1+v+v^2}{C}.
\]
Indeed $\lambda D^2\le Cn$, and for $K\le n$ we use $m_0\ge K/2$.
The determinant of $\Lambda^{-1/2}H(x_*)\Lambda^{-1/2}$ is at most the
product of its diagonal block determinants by the Schur complement.
The spatial block has excess trace at most $pL/(\lambda A)$ and the level
entry is at most $1+4pK^4$ by~\eqref{eq:margin}. Consequently
\begin{align*}
 \tfrac12\log\frac{\det H(x_*)}{\det\Lambda}
 &\le \frac n2\log\left(1+\frac{p}{Cn}(1+v+v^2)\right)
           +\tfrac12\log(1+4pK^4)\\
 &\le C_n(K)+\tfrac12\log(1+4CK^4)+N/C .
\end{align*}
Here $1+v+v^2\le(1+v)^2$ and $1+4pK^4\le(1+4CK^4)(1+p/C)$.
Use $m_0\le C_n(K)$, $\min\{n,K\}\le2C_n(K)$ and $\log(1+K)\le C_n(K)$
in~\eqref{eq:comparison} to obtain
\[
 \alpha N\le10C(1+C_n(K))+N/C .
\]
The bound also holds for separation with $K$ replaced by $V_0$. Since $1/C=\alpha/10$,
a common budget in either run is
\begin{equation}\label{eq:cutoff}
 N_{\max}(v_0)=\left\lceil(100C/\alpha)(1+C_n(v_0))\right\rceil,\qquad
 v_0\in\{K,V_0\}.
\end{equation}
At this cutoff the smooth candidate $y$ has the required accuracy. The initial
call can be counted separately. To implement the budget using arithmetic and
comparisons, replace $C_n(v_0)$ by $v_0$ when $v_0\le n$ and by
$n\lceil\log_2(1+v_0/n)\rceil$ otherwise. Both upper bounds are within
constant factors. Repeated doubling and an integer search take
$O(1+C_n(v_0))$ additional arithmetic steps.

\subsection{Strong convexity}

If $f(y)-f_*\le E$, then $\|y-y_*\|\le\sqrt{2E/\mu}$. This follows by applying
strong convexity to the feasible segment from $y_*$ to $y$ and taking the limit at
$y_*$. Each restart discards the rows, accumulated tangents and unfinished inverse
updates. It initializes a diagonal matrix with $O(n^2)$ work.

\paragraph{Smooth objectives.}
Set $q=\sqrt{L/\mu}$, $b=\min\{n,q\}$ and $B_0=2+(q/n)^2$. First use the
smooth method with target $\max\{\delta,\mu D^2/B_0\}$. After obtaining an
error guarantee $E>\delta$, restart at the new point with the distance bound
$\sqrt{2E/\mu}$ and target $\max\{\delta,E/B_0\}$.
If $K\le q\sqrt{B_0}$ one run suffices. For $q>n$ this already gives the
desired order. For $q\le n$ use $K\le\sqrt3q$ to get $C_n(K)\le K=O(C_q(K))$.
Otherwise there are $O(1+\log(K/q)/\log B_0)$ stages, each costing at most
\[
 O(1+C_n(\sqrt{2B_0}\,q))=O(n\log(1+q/n)).
\]
For $q\le n$ the product is $O(q\log(1+K/q))$. For $q>n$,
$\log B_0\asymp\log(1+q/n)$ and the product is $O(n\log(1+K/n))$.
Appendix~\ref{app:bounded} covers nearly equal curvatures.

\paragraph{Lipschitz objectives on the original ball.}
Assume $0<\mu D\le G/2$. For a target $E<GD$ use radius $r=E/(2G)$.
At a restart with distance bound $D'$ to $y_*$, the comparison center is within
$D'+r$ of the current point. Translate the starting point and the regularizer
origin to that point and use $D'+r$ for the localization radius. Keep the
original domain and its domain cuts unchanged.

For $\delta\ge E_0=\mu D^2$ a single run suffices. Otherwise put
$E_c=G^2/(\mu n)$. From $E_0$ halve the scale, clipping the last target to
$\max\{\delta,E_c\}$, until that scale is reached or exceeded in accuracy.
Initially only $D\le\sqrt{2E_0/\mu}$ is needed. A reduction to $E$ costs
$O(1+G^2/(\mu E))$ since the previous scale is at most $2E$.
The sum is geometric up to the clipped last stage, of order
$O(\min\{G^2/(\mu\delta),n\})$, with zero reductions if $E_c\ge E_0$.
If $\delta<E_c$, one last run from distance at most $\sqrt{2E_c/\mu}$ costs
$O(1+n\log(1+(E_c/\delta)^2))$. For $E_c/\delta>1$ this gives
$O(1+C_n(G^2/(\mu\delta)))$ since $G^2/(\mu\delta)=nE_c/\delta$.
These calculations prove all the iteration counts in Theorem~\ref{thm:upper}.

\section{A deterministic schedule for the current inverse}\label{app:schedule}

\begin{proposition}[Scheduled inverse]\label{prop:inverse}
Fix a positive diagonal matrix $\Lambda$. Write
$S=\Lambda+\sum_i v_i a_i a_i^\top$ with $O(d)$ rows and $v_i>0$.
Initially there are no rows. At most one row is inserted or removed per request.
Each identifier keeps its vector $a_i$ throughout its lifetime, and a replacement
requires a removal and a fresh insertion. Assume that the Euclidean change in the
log weights of persistent rows is at most an absolute constant $D_0$ per request.
One can return $M_0^{-1}$ with $S/2\preceq M_0\preceq2S$ in $O(d^2)$
operations per request in the worst case.
\end{proposition}

\begin{proof}
Use distinct identifiers that are never reused. Each request occupies a slot.
Random access to stored scalars and indices is at unit cost and jobs can be
paused between elementary operations. The initial inverse is diagonal.

\paragraph{Periods and deadlines.}
Use periods $k=2^j$ for $0\le j\le J_0$ with
$\sqrt d\le2^{J_0}<2\sqrt d$. At every positive multiple $t$ of $k$, start
a job for the rows at time $t$ and finish it in slots $t,\ldots,t+k-1$.
Level zero answers in the current slot. Each job produces an explicit inverse for
its own row set with each stored weight within a multiplicative factor
\[
 f_j=1+\frac{1}{4(j+1)}
\]
of its value at launch. At the top level rebuild exactly. Otherwise use the latest
parent of period $2k$ ready before slot $t$, or the empty initial state if none is
ready. For $t=mk$ the parent input time is
$p_0=2k\max\{0,\lfloor m/2\rfloor-1\}$. A positive parent completes at
$p_0+2k-1<t$, whereas the next parent cannot complete before $t$.
Thus $t-p_0\le3k$, including startup.

Retain the parent's stored weight on each survivor if it meets the new tolerance,
and refresh it to the true weight otherwise. Insert new rows at true weights and
remove absent rows. The multiplicative inequalities hold term by term, giving the
claimed spectral comparison since $f_0=5/4<2$.

\paragraph{Rank of the update.}
On the rows surviving the whole interval the Euclidean drift of true log weights
is at most $3kD_0$. An inherited weight that needs refreshing has true log drift
greater than
\[
 \log f_j-\log f_{j+1}\ge\frac{1}{5(j+1)(j+2)} .
\]
Squaring and summing bounds the number refreshed by
$225D_0^2k^2(j+1)^2(j+2)^2$. At most $3k$ identifier changes occurred.
A row reinserted after removal receives a fresh identifier. Counting a replacement
twice, the number $r$ of row operations is $O(\min\{d,k^2(j+1)^4\})$.

\paragraph{Cost of one job.}
Use multiplication in $O(s^{2.4})$ operations for square matrices of order $s$
\citep{CW}. Recursive block inversion by Schur complements gives the same order
for positive definite inverses. For $1\le r\le d$ the products
\[
 (d\times d)(d\times r),\qquad (r\times d)(d\times r),\qquad
 (d\times r)(r\times d)
\]
cost $O(d^2r^{0.4})$ by tiling into $r\times r$ squares. Rounding block sizes
up affects constants only. If $r>d$ rebuild directly.
Remove obsolete contributions before adding fresh ones. For each batch use
\[
 (S\pm UU^\top)^{-1}
 =S^{-1}\mp S^{-1}U(I\pm U^\top S^{-1}U)^{-1}U^\top S^{-1}.
\]
In the minus case the retained matrix dominates $\Lambda$, so the inner matrix
is positive definite by the Schur complement. Including the dense copy, the
cost is $O(d^2(1+r^{0.4}))$. A top-level rebuild costs $O(d^{2.4})$.

\paragraph{Worst-case scheduling.}
Give each job its work bound divided by its period, rounded up, in each of its
slots. The total quota per slot is at most an absolute multiple of
\[
 \frac{d^{2.4}}{2^{J_0}}+
 d^2\sum_{j=0}^{J_0-1}\left(2^{-j}+2^{-j/5}(j+1)^{8/5}\right)=O(d^2).
\]
The ratio of successive terms in the second series tends to $2^{-1/5}<1$.
Dyadic upper bounds for the powers suffice for integer quotas. Round each
positive base up to a power of two, then round the fractional exponent up.
This changes each budget by at most a constant factor plus one operation.

At coincident starts copy only the identifiers, scalar weights and references to
immutable rows and completed parent arrays. Merging identifiers in insertion
order costs $O(d\log(2d))$ over all levels at a slot. Charge dense copies and
initialization to their jobs. Retain a parent until its last child finishes and
reuse buffers. At a restart discard unfinished jobs by dropping references to
their workspaces. No immediate clearing of dense arrays or waiting for unfinished
jobs is necessary.
\end{proof}

\paragraph{Application to Theorem~\ref{thm:upper}.}
Request an inverse just after each edit and before recentering.
For the rows surviving until the next request, the relative slack changes have
Euclidean norm at most $\|x_+-x\|_{J_+}<0.001$ by Lemma~\ref{lem:recenter}.
For a slack ratio $a\ge2/3$, $|2\log a|\le3|a-1|$. Thus the log weights
$\log s_i^{-2}$ drift by at most $0.003$ in Euclidean norm.
Reference corrections leave the current slack unchanged at the edit point.
Proposition~\ref{prop:inverse} applies to $S=H$.
Adding $k e_te_t^\top$ when needed preserves the factor-two order and costs one
inverse update. Evaluating the gradient and applying $M^{-1}$ each take $O(d^2)$
work. The inner step count is constant, and $d\le n+1$. Together with the exact
reference updates in Section~\ref{sec:work} and the budgets in Appendix~\ref{app:tasks},
this completes Theorem~\ref{thm:upper}. \hfill$\square$

\section{Deterministic arithmetic bounds for a fixed separation oracle}\label{app:det}

\subsection{Computational model and precision}\label{det:model}

Let $0<\varepsilon\le R$, let $K\subseteq[-R,R]^n$ be convex, and put
$\ell=\log(R/\varepsilon)$ and $\kappa=nR/\varepsilon$. A fixed oracle is a
function of the query point $w$ alone. It certifies $w\in K$ or returns an
oriented closed halfspace containing $K$ and strictly excluding $w$. A halfspace is given
by its normal and offset. The
solver must find a point in $K$ or correctly report that $K$ contains no
closed Euclidean ball of radius $\varepsilon$. In particular, if the set is
itself such a ball, only a point in the ball is a correct answer.

A scalar step accesses a bounded number of words and uses a fixed finite
library of bounded-arity semialgebraic functions or tests. Examples include
arithmetic, comparisons and square root. Partial operations have specified
semialgebraic domains. Control and addresses may depend on earlier discrete
outcomes, with bounded branching per step. Only bounded-outcome tests can
convert real data into discrete information. This excludes real-index
lookup, unbounded real-to-integer conversion and unit-cost vector arithmetic.
For each $(n,R,\varepsilon)$ the solver may have arbitrary finite code and
precomputed words independent of the oracle. All operation counts are online.
Constants may depend on the library and the per-step bounds. For randomized
solvers we assume measurability and allow an independent random tape of
arbitrary scalar values. Fixing the tape gives a deterministic computation.

Let $T$ count scalar steps outside the oracle and $Q$ count calls. Queries
specify $n$ coordinates, possibly by reference, and reply coordinates are
available for scalar access. The charge $T+nQ$ accounts for the coordinates
even when an entire stored query can be passed by reference. A lower bound
on this charge applies to total time up to constants when transmitting
a query costs $\Omega(n)$. To infer a bound for $T$ alone we impose a query
budget.

\begin{theorem}[Proposed deterministic lower bound]\label{det:lower}
For some $c,C>0$, all sufficiently large $n$ and all $\ell\ge C\log n$,
every correct deterministic solver has a fixed input consisting of one
closed $\varepsilon$-ball and one separation map on which
\[
             T+nQ\ \ge\ c n^2\ell\min\{n,\ell\}.
\]
\end{theorem}

For $Q=O(n\log\kappa)$ the $nQ$ term is lower order throughout this range.
When $\ell\ge n$ this gives $\Omega(n^3\log\kappa)$ scalar work, hence
$\Omega(n^2)$ work per call on average on a hard input. Theorem~\ref{det:upper}
also gives the matching online bound for $C\log n\le\ell\le n$.

The precision restriction matters. Start at $x=0$ and on each rejection
update $x\gets x+\varepsilon g$ for a unit inward normal $g$. If
$B(z,\varepsilon)\subseteq K$, then $g^\top(z-x)\ge\varepsilon$, whence
\[
    \|x+\varepsilon g-z\|^2\le\|x-z\|^2-\varepsilon^2,
    \qquad \|z\|^2\le n(R-\varepsilon)^2 .
\]
After more than $n(R/\varepsilon-1)^2$ rejections a negative answer is
valid. With square root the work per step is $O(n)$. Thus even at the
diverging ratio $R/\varepsilon=1+\sqrt{\log n}$, the solver uses
$Q=O(n\log\kappa)$ and $T+nQ=O(n^2\log\kappa)$.

\subsection{A block of queries on a graph}\label{det:geometry}

We prove Theorem~\ref{det:lower} by exhibiting an interaction that preserves
many candidate balls. Rescale to $R=1$ and $\varepsilon=e^{-\ell}$.
Rescaling queries, replies and the final point costs $O(n)$ per vector, so
the change in the charge is at most a constant factor and an additive
$O(n)$. We may augment the library with ordinary arithmetic for this
reduction. Set
\[
\begin{aligned}
 d&=2\lfloor n/4\rfloor, & m&=r=d/2, &
 q&=\lfloor\alpha\min\{d,\ell\}\rfloor,\\
 s&=dq, & J&=\lfloor d\ell/64\rfloor, & H&=Jq+1.
\end{aligned}
\]
Choose $\alpha>0$ small and then $C$ large. In particular $q\ge1$ for large
$n$. A block ends at $s$ scalar steps, $q$ calls or a terminal event,
whichever comes first. Test a point output by one extra call. A negative
answer and an invalid operation are also terminal events.

Let $M$ be a $d\times d$ matrix with entries bounded in absolute value by
$1/(4d^{3/2})$. Candidate centers have the form
\[
 p(z)=(z,Mz,0),\qquad z\in P\subseteq P_0=[-1/4,1/4]^d,
\]
with zero padding to dimension $n$. Since
$\|M\|_{\mathrm{op}}\le 1/(4\sqrt d)$, the balls lie in the prescribed
box. Keep a table of queried points and their answers. A table is compatible
with $P$ if each stored cut strictly rejects its query and contains
$B(p(z),\varepsilon)$ for every $z\in P$. All repeated queries receive their
stored answer. Write $\delta=e^{-\ell/4}$ and $\tau=e^{-3\ell/4}$.

\begin{lemma}[One cut per block]\label{det:block}
There exists a single $M$ as above with the following property. For every
starting state, convex body $P\subseteq P_0$ with centroid $c$, compatible
table of size at most $H$, and coordinate $m$-plane $E$ in $\mathbb R^d$,
one can run a block of rejecting replies so that the enlarged table is
compatible with
\begin{equation}\label{det:retained}
 P'=P\cap\{z:\Delta^\top(z-c)\ge4\tau\}
 \quad\text{for some }\Delta\in E,\qquad
 \delta/2<\|\Delta\|<\delta .
\end{equation}
\end{lemma}

The choice of $E$ will ensure that $P'$ has a constant fraction of the
volume of $P$. The difficulty is to use just one constraint
\eqref{det:retained} for the entire block, even if the solver has stored
$M$ in advance.

\subsection{Trial replies and perturbations}\label{det:trials}

Fix $M$, the starting state, $P$, $E$ and the table. Write a query as
$(x,y,*)$ using the first two $d$-coordinate blocks. Draw $b$ uniformly from
$(-1,1)^d$ and independently draw $e$ uniformly from the open ball of radius
$\tau/(100d)$ in $\mathbb R^d$. Put
\[
 a_*=-M^\top b+e,\qquad
 F_a(x,y)=a^\top(x-c)+b^\top(y-Mc).
\]
The trial uses $a=a_*$, and $(a_*,b)$ has a density. At a fresh query choose
the first applicable rule below, breaking ties in a fixed order. The primed
variables range over the returned halfspace.

\begin{enumerate}
\item If $|x_i|>1$ for some $i$, return $\xi x'_i\le1/2$ with
$\xi=\operatorname{sign}(x_i)$.
\item Otherwise, if $F_a(x,y)\le\tau$, return $F_a(x',y')\ge2\tau$.
Call this the main cut.
\item In the remaining case $\|x-c\|\le2\sqrt d$ and
$b^\top(y-Mx)>\tau-e^\top(x-c)>3\tau/4$. Since $\|b\|_\infty\le1$, we can
choose a signed row with $\xi(y-Mx)_i>\tau/(2d)$, $\xi\in\{-1,1\}$.
Return $\xi(y'-Mx')_i\le\tau/(4d)$.
\end{enumerate}

Coordinate and row cuts contain every candidate ball. For a row cut the
normal has norm at most $2$ and $2\varepsilon<\tau/(4d)$. The trial main
cut may exclude candidate balls. We seek to replay the trial with $a$
changed to $a_*+\Delta$ as in \eqref{det:retained}, holding $b$ fixed.
The computation follows the same discrete branches with new real values.
We preserve which cuts are used, strict rejection by each chosen cut and
the pattern of repeats. For example, a main cut requires only
$F_a(x,y)<2\tau$ at the new query. We can drop the tests that selected it
in the trial. Consequently the unused rows of $M$ enter the replay only
through data already accessed.

For $z\in P'$ one has
\[
 F_a(z,Mz)=(e+\Delta)^\top(z-c)\ge4\tau-\tau/100 .
\]
The main normal has norm at most $3\sqrt d$ and
$3\sqrt d\,\varepsilon<\tau$, so the cut contains the whole ball.
A successful replay proves the block assertion for this state, including
any recorded terminal event.

\subsection{Shared data and a polynomial description}\label{det:path}

Record the discrete branches, the types and indices of replies, the
references for repeats and the gate signs specified below. Each scalar step
has a bounded number of labels and each call has $O(d+H+q+1)$ possible
labels. At a fixed starting state the discrete history determines addresses.
Hence some pattern has probability at least
\begin{equation}\label{det:probability}
 p_0=\exp\{-A[s+q\log(d+H+2)]\}
\end{equation}
for a constant $A$. The sets of trials following each path and the gate
outputs on them are semialgebraic. By cell decomposition
\citep[Chapter~1]{coste}, up to a null set every trial belongs to an open
piece on which the pattern is constant and the gate outputs are continuous.
We discard the exceptional trials before choosing the pattern.

Place into a list $\theta$ the old scalars used by gates or tests, literal
constants, old coordinates used in queries, selected rows, pre-block points
involved in repeats and their answers, and $c,Mc,\tau$. The same list works
for every trial on this pattern at this state. Replies generated within the
block are expressions in $a,b,\theta$. Each call needs $O(d)$ wires to
present the query, specify a cut and test strict rejection. Thus for small
enough $\alpha$ and large $d$,
\begin{equation}\label{det:parameters}
 h=\dim\theta\le A_0(s+dq+d)\le d^2/16 .
\end{equation}
The count even permits free routing and copying of words determined by the
discrete history. One simply follows each wire back to its source.

Across all states there are at most $\exp(O(d^2\log d))$ abstract
descriptions. Specify $O(s+dq+d)$ bounded-arity gates by their types and by
wire numbers or parameter slots for the operands. Old table indices disappear
once their data become parameters. There are at most $2^d$ choices of $E$.
This count covers arbitrary advice values and memory states. In contrast,
\eqref{det:probability} bounds the number of patterns needed at one fixed
state.

Fix $b$ and $v=\pi_{E^\perp}a_*$. Let $u=\pi_E a$ vary and identify the
coordinate subspaces with their coordinate vectors. Lift the path to
variables $X=(u,\text{gate outputs})$. We obtain triangular polynomial
equations $G(X)=0$ with invertible Jacobian in the outputs and strict
polynomial guards $P_j(X)>0$. The numbers of variables, equations and guards
are $O(s+dq+d)$, and their degrees are bounded in terms of the library.

To see this for a scalar gate, take a fixed Boolean polynomial description
of its graph and record the constituent signs. At an input $x$ and output
$z$, some vanishing polynomial $f(x,z)$ is nonzero as a univariate
polynomial in $z$. Otherwise the same signs would hold on a vertical
interval, contradicting single-valuedness. At a root of order $k$ use
$\partial_z^{k-1}f=0$ as the triangular equation and keep the strict sign of
$\partial_z^k f$. Recording the derivative signs costs boundedly many
choices per gate. Domain membership and terminal branches use their defining
tests. Include strict rejection by the chosen cuts among the guards.

Consider the connected component $\mathcal D$ of the trial in
$\{G=0,\ P_j>0\ \forall j\}$. By the implicit function theorem it is a
real analytic manifold with local coordinates $u$. Near the trial the
continuous gate outputs follow this sheet by local uniqueness. Every
remaining zero sign in the computation therefore holds on an open part of
$\mathcal D$ and, by analytic continuation, everywhere on it. The same
argument preserves equality of a repeated query with its earlier occurrence.
For a fresh query, its squared distance to each older point is nonzero at
the trial. The zero set of each such function is closed with empty interior
in $\mathcal D$. We may omit all these noncollision tests from the lifted
system, since their finitely many exceptional sets leave a dense set of
valid paths.

Put $u_*=\pi_E a_*$. If any point of $\mathcal D$ has
$\|u-u_*\|\ge\delta$, connectedness gives a nonempty open subset with
$\delta/2<\|u-u_*\|<\delta$. A point there avoiding collisions yields the
replay. Thus if the block assertion fails, every generic trial on the
chosen pattern satisfies
\begin{equation}\label{det:small}
             \|u-u_*\|<\delta\qquad\text{throughout its component}.
\end{equation}

\subsection{Regular polynomial witnesses}\label{det:witness}

Take $r$ trials with the chosen generic pattern. On each component use
\[
 f(X)=\frac{\prod_jP_j(X)}{(1+\|X\|^2)^D},\qquad
 D=1+\sum_j\deg P_j ,
\]
where the empty product equals one. This positive function tends to zero
both at infinity and at the finite boundary. Indeed, a finite limit
satisfying all guards strictly would belong to the same component by
relative closedness. Positive superlevel sets are therefore compact.
Under \eqref{det:small}, $u$ is bounded, so $f(X)+\eta^\top u$ attains an
interior maximum for all sufficiently small $\eta$. At the trial $X_*$,
choose the oscillation of the linear term on the component less than
$f(X_*)/2$. It then suffices to maximize over the compact superlevel set
$f\ge f(X_*)/2$.

Use a single $\eta\in\mathbb R^m$ for all $r$ trials. In the coordinates
$u$ the maps $X\mapsto-\nabla_u f(X)$ agree on overlapping charts of each
component because they use the same coordinate projection. By Sard's
theorem \citep{detSard}, one can avoid the union of their $r$ sets of
critical values in an arbitrarily small ball. For this choice of $\eta$
each maximum is nondegenerate.

Lift evaluation of $f$ using $O(s+dq+d)$ additional triangular gates,
forming the denominator with the original $X$. Write $Y$ for all primal
variables, $f_{\mathrm{out}}$ for the output and $G_1=0$ for the enlarged
equation system. The Lagrange multiplier equations
\begin{equation}\label{det:lagrange}
 G_1(Y)=0,\qquad
 \nabla_Y\big(f_{\mathrm{out}}+\eta^\top u+\lambda^\top G_1(Y)\big)=0
\end{equation}
are square in $(Y,\lambda)$ and have bounded degree. Their Jacobian at the
maximum is invertible. Indeed, a kernel vector has tangent primal part.
Testing the stationarity row against tangent vectors shows that this part
lies in the kernel of the Hessian of the restricted objective.
Nondegeneracy forces the primal part to vanish, and full row rank of
$DG_1$ then forces the multiplier part to vanish.

\paragraph{How often witnesses occur.}
Draw $r$ independent trials and put $B=[b_1,\ldots,b_r]$. Condition on all
trials having the chosen generic pattern. The trials remain independent,
with each $b_i$ having density relative to uniform at most $1/p_0$. Given
the other columns, the probability of distance at most $t\le1$ from their
span is bounded by
\[
                p_0^{-1}(A_1\sqrt d)^d t^{d-r+1}.
\]
Indeed, rotate the cube, which lies in a ball of radius $\sqrt d$, so the
span lies in the first $r-1$ coordinates. Within that ball, a product of boxes
of half-widths $\sqrt d$ and $t$ covers the $t$-neighborhood of the span. Taking
\[
          t=\left(\frac{p_0}{2r(A_1\sqrt d)^d}\right)^{1/(d-r+1)}
\]
and applying a union bound gives $\sigma_{\min}(B)\ge t/\sqrt r$ with
conditional probability at least $1/2$. To see this, for any unit
coefficient vector, project away all columns except one whose coefficient
has magnitude at least $1/\sqrt r$.

For each trial take the regular witness of \eqref{det:lagrange}, write
$w_i=u_i+v_i$ for its reconstructed $a$ vector, and put $W=[w_1,\ldots,w_r]$.
By \eqref{det:small}, $\|w_i+M^\top b_i\|\le2\delta$. With $B^\dagger$
the left pseudoinverse, we have $\|B^\dagger\|_{\mathrm{op}}\le\sqrt r/t$.
Thus with unconditional probability at least $p_0^r/2$ there are witnesses
satisfying
\begin{equation}\label{det:near}
\begin{aligned}
 U&=M^\top-(W+M^\top B)B^\dagger,\qquad UB=-W,\\
 \|U-M^\top\|_{\mathrm F}&\le 2r\delta/t\le \rho,\qquad
 \rho=e^{-\ell/8}.
\end{aligned}
\end{equation}
We check the last inequality below. For fixed $M$, existence of the
witnesses with the stated rank and distance bounds depends only on $B$ once
all other variables are quantified out. It is a semialgebraic event.
Its probability under uniform $B$ is thus at least $p_0^r/2$.

\paragraph{Dimension saved by sharing data.}
Use projected coordinates $(U,B)$ of dimension $D_0=d^2+dr$. Add $h$
shared parameters, the common tilt $\eta$, $r$ free vectors $v_i$ of
dimension $d-m$ and the local variables of the $r$ copies of
\eqref{det:lagrange}. Impose these systems and $UB=-W$. The full equation
map has surjective differential at each selected witness. Each local
system is nonsingular in its own local variables. The matrix $U$ is absent
from those systems and varying it realizes every change in $UB$ since
$B$ has full column rank. Starting data that might depend on $M$ are now
independent parameters. The total number of variables is $N=O(d^2+ds)$.
Subtracting the number of equations gives
\begin{equation}\label{det:codim}
 k'=D_0+h+m+r(d-m)-dr=D_0+h+m-rm,\qquad
 D_0-k'\ge d^2/8
\end{equation}
by \eqref{det:parameters} for large $d$. Using a separate copy of the old
data for each trial would lose this saving.

\subsection{A uniform bound over all starting states}\label{det:count}

Fix an abstract description and write its full polynomial map as
$\Psi:\mathbb R^N\to\mathbb R^{N-k'}$. The zero set can have singular
points and components of larger dimension. Take regular values
$\zeta_j\to0$ by Sard's theorem. Each nonempty fiber
$\Psi^{-1}(\zeta_j)$ is a smooth real algebraic set of real dimension $k'$.
The submersion theorem approximates every regular zero by points of these
fibers for all sufficiently large $j$.

Place a grid of mesh $\rho$ in $[-2,2]^{D_0}$ in the projected coordinates,
using $S=O(D_0/\rho)$ affine hyperplanes. Viewed in $\mathbb R^N$, these
planes realize at most
\[
                         \exp(O(N))(S+1)^{k'}
\]
sign patterns on each fiber. This is the bounded-degree case of
\citet[Theorem~1.1]{detBarone}. In their sum over $0\le i\le k'$ the
binomial coefficients involving $N$ are at most $2^{N+1}$, the degree of
every grid plane is one and the degrees defining the fibers are bounded
independently of $N$. The estimate counts every grid cell hit by the
projection, including faces. Thus the volume in $[-1,1]^{D_0}$ within
supremum distance $2\rho$ of the projection is at most
\begin{equation}\label{det:tube}
                  \exp(O(N))(A_2D_0)^{k'}\rho^{D_0-k'}.
\end{equation}
Indeed, each enlarged cell contributes at most $(6\rho)^{D_0}$, and for
$\rho<1/4$ only projected points inside the larger box matter. The closed
$\rho$-neighborhood of the projected regular zeros in the inner box lies
in the lower limit of these enlarged sets. First choose a regular witness
at distance less than $3\rho/2$, then approximate the witness along the
regular fibers. Fatou's lemma transfers \eqref{det:tube} to the desired
neighborhood.

Draw $M$ uniformly in its small entry cube and $B$ independently uniformly
in its cube. Their joint density is at most $\exp(O(d^2\log d))$. Union over
the descriptions counted in Section~\ref{det:path}, using one description
in all $r$ systems. By \eqref{det:codim} and \eqref{det:tube}, the
probability that $(M^\top,B)$ is within $\rho$ of any projected regular
zero is bounded by
\begin{equation}\label{det:exception}
                  \exp\{A_3(d^2\log d+ds)-d^2\ell/64\}.
\end{equation}
This finite union of neighborhoods covers every witness in
\eqref{det:near}, regardless of the starting state, table or advice.

To compare the bounds, $H=O(d^2(1+\ell))$ and
$q\le\alpha\min\{d,\ell\}$. By \eqref{det:probability} and
$\min\{d,\ell\}\log(1+\ell)\le d\ell$,
\[
 \log(1/p_0)\le A_4\alpha d\ell,\quad
 \log(2r/t)\le A_5(\log d+\alpha\ell),\quad
 ds\le\alpha d^2\ell .
\]
Choose $\alpha$ sufficiently small and then $C$ sufficiently large. The
middle estimate gives $2r\delta/t\le e^{-\ell/8}$ and the other estimates
make \eqref{det:exception} strictly smaller than $p_0^r/2$. By averaging,
there is an $M$ for which the conditional probability over $B$ is below
$p_0^r/2$. Failure at even one starting state would imply the opposite
inequality by \eqref{det:near}. This proves Lemma~\ref{det:block}.

\subsection{Surviving volume and a single oracle}\label{det:volume}

For a compact convex body $P$ let
$w_P(v)=\max_{x,y\in P}v^\top(x-y)$. Whenever
$\operatorname{vol}(P)>d^{d/4}\delta^{d/2}$, there is a coordinate
$m$-plane $E$ on which $w_P(v)\ge\delta$ for every unit vector $v$.
Otherwise, select $m$ thin unit vectors successively. At each step choose
a coordinate $m$-plane avoiding all previous pivot coordinates and use the
largest absolute coordinate of the new vector as its pivot, of magnitude
at least $1/\sqrt d$. Append the remaining coordinate functionals as rows.
With the pivot columns first in their order of choice the resulting matrix
is triangular with absolute determinant at least $d^{-d/4}$. It maps $P$
inside a box of volume at most $\delta^m$ because the remaining widths are
at most one. This contradicts the assumed volume.

Choose this $E$ in \eqref{det:retained}. By Gr\"unbaum's inequality
\citep[Section~1]{detGrunbaum}, the halfspace through the centroid retains
at least $1/e$ of the volume. The boundary shift is
$4\tau/\|\Delta\|\le8e^{-\ell/2}$. In a direction of width $w$, a
perpendicular section of area $A$ spans two cones inside $P$ with combined
volume $Aw/d$. A slab of thickness $a$ therefore has relative volume at
most $da/w$. Here the lost fraction is at most
$8de^{-\ell/2}/\delta=8de^{-\ell/4}$. At least $1/4$ survives in the
specified precision range. This argument applies throughout the first
$J$ blocks because
\[
              2^{-d}4^{-J}>d^{d/4}e^{-d\ell/8}
\]
for large $C$ and $n$, using $J\le d\ell/64$.

At any prefix choose a surviving $z$ and complete the table as follows.
On a fresh input return membership inside $B(p(z),\varepsilon)$ and,
outside it, the supporting hyperplane normal to the radius towards the
query. Each recorded reply is valid. The resulting fixed map reproduces
the entire prefix for the deterministic solver. A terminal event would
give an incorrect execution, since even a putative output point has been
rejected. Consequently $J$ full blocks are possible. Select any final
surviving parameter and complete the table once. Each block costs at
least $s$ because $nq\ge s$, giving
\[
 T+nQ+n\ge Js=\Omega\big(d^2\ell\min\{d,\ell\}\big).
\]
Since $d=\Theta(n)$ this proves Theorem~\ref{det:lower}.

\subsection{Two matching algorithms with free preprocessing}\label{det:algorithms}

\begin{theorem}[Online cost with precomputed data]\label{det:upper}
For $n\ge2$ and $0<\varepsilon\le R$, in the model of
Section~\ref{det:model} with ordinary arithmetic and comparisons, a
deterministic solver achieves
\[
  Q=O(n\log\kappa),\qquad
  T+nQ=O\big(n^2\log\kappa\min\{\log\kappa,n\}\big).
\]
Thus for $\ell\ge C\log n$ the optimal deterministic worst-case online
charge is $\Theta(n^2\ell\min\{n,\ell\})$. The same order holds for $T$
under $Q\le A n\log\kappa$ for any sufficiently large fixed $A$.
\end{theorem}

\begin{proof}
Both algorithms store a finite decision tree for the specified parameters.
Each node represents a localization polytope $D$, initially the box, and
stores a rounded centroid or a terminal decision. Each rejection selects
a successor by bounded branching on a rounded direction. We choose between
the two trees by comparing $\log\kappa$ with $n$ in preprocessing.

\paragraph{Rounding in the original coordinates.}
Query a point $x$ in the box within $\varepsilon/(100n)$ of the centroid
of $D$, returning it on acceptance. Otherwise normalize the inward normal
$g$ to $\|g\|_\infty=1$. By binary search round to $h$ with
$\|h-g\|_\infty\le\varepsilon/(8nR)$. Comparing the original coordinates
to dyadic multiples of their maximum magnitude suffices, at cost
$O(n\log\kappa)$. We have $\|g\|\ge1$ and $h\ne0$. Replace $D$ by
$D\cap\{w:h^\top(w-x)\ge0\}$.

If $B(z,\varepsilon)\subseteq K$, then for each $w\in B(z,\varepsilon/2)$,
\[
 g^\top(w-x)\ge\varepsilon/2,\qquad
 |(h-g)^\top(w-x)|\le2nR\|h-g\|_\infty\le\varepsilon/4 .
\]
Thus this same half-radius ball survives every rounded cut. Its volume
is at least $(\varepsilon/\sqrt n)^n$ by the inscribed cube. Under the
ball hypothesis every width of $D$ is at least $\varepsilon$. By the slab
estimate of Section~\ref{det:volume}, moving the plane from the centroid
to $x$ costs at most $1/100$ of the volume. Each rejection therefore removes
a fraction at least $1/e-1/100$. Choose $J_*=O(n\log\kappa)$ with
\[
        (1-1/e+1/100)^{J_*}(2R)^n<(\varepsilon/\sqrt n)^n.
\]
After $J_*$ rejections, or whenever $D$ loses full dimension, a negative
answer is correct. The tree stores the next centroid rounded in the box
on a grid of mesh at most $\varepsilon/(100n^{3/2})$. Supplying it costs
$O(n)$. This gives $T+nQ=O(n^2\log^2\kappa)$.

\paragraph{Rounding in simplex coordinates.}
Rescale to $R=1$. Here we preserve $K\subseteq D$ and store a negative
answer whenever $D$ contains no $\varepsilon$-ball. Otherwise choose a
maximum-volume simplex with vertices $p_0,\ldots,p_n$ in $D$, which exists
by compactness. For $A=[p_1-p_0,\ldots,p_n-p_0]$,
\[
 \operatorname{conv}\{0,e_1,\ldots,e_n\}
 \ \subseteq\ A^{-1}(D-p_0)\ \subseteq\ [-1,1]^n .
\]
Indeed, replacing $p_i$ for $i\ge1$ by a point of $D$ multiplies the absolute
determinant by the absolute value of that point's $i$th simplex coordinate.
Consequently
\[
 w_D(v)\ge\|A^\top v\|_\infty,\qquad
 \operatorname{diam}(A^{-1}D)\le2\sqrt n,\qquad
 \|A^{-1}\|_{\mathrm{op}}\le\sqrt n/\varepsilon .
\]
The last bound uses diameters of a contained $\varepsilon$-ball.
Store a dyadic $B$ approximating $A$ to entrywise error at most
$\varepsilon/(100n^2)$. Then $B=A(I+E)$ with
$\|E\|_{\mathrm{op}}\le1/(100\sqrt n)$. The singular values of $I+E$ are
between $1/2$ and $2$. Since $A^\top B^{-\top}=(I+E)^{-\top}$,
\[
 \operatorname{diam}(B^{-1}D)\le4\sqrt n,\qquad
 \|B^{-1}\|_{\mathrm{op}}\le2\sqrt n/\varepsilon,\qquad
 w_D(B^{-\top}h)\ge\frac{\|h\|}{2\sqrt n}.
\]
Store the rounded centroid $x$ as before. Both $B$ and $x$ use
$O(\log\kappa)$ bits per entry.

Query $x$ and on rejection let $g$ be the original inward normal. Compute
$B^\top g$ and round the transformed direction according to
\[
 u=\frac{B^\top g}{\|B^\top g\|_\infty},\qquad
 \|h-u\|_\infty\le\frac{1}{4096n^3},\qquad \beta=\frac{1}{512n^2}.
\]
The online cost is one matrix--vector product and $O(n\log n)$ further
operations. The node indexed by $h$ represents
\[
           D'=D\cap\{z:h^\top B^{-1}(z-x)\ge-\beta\}.
\]
All inverses are used during preprocessing. For $z\in D$, the diameter
bound and the rounding error of $x$ give $\|B^{-1}(z-x)\|\le5\sqrt n$,
whence
\[
            |(h-u)^\top B^{-1}(z-x)|\le\frac{5n}{4096n^3}<\beta.
\]
For $z\in K$, the exact product with $u$ equals
$g^\top(z-x)/\|B^\top g\|_\infty\ge0$. This proves $K\subseteq D'$.

Put $v=B^{-\top}h$. Since $\|h\|\ge1/2$, we have
$w_D(v)\ge1/(4\sqrt n)$. Also $w_D(v)\ge2\varepsilon\|v\|$ by the contained
ball. Relative to the cut of normal $v$ through the true centroid, the
fraction of volume lost from the discarded side is at most
\[
 \frac{n}{w_D(v)}
 \left(\frac{\varepsilon\|v\|}{100n}+\beta\right)
 \le\frac1{200}+\frac{4n\sqrt n}{512n^2}<\frac1{50}.
\]
Each rejection removes at least $1/e-1/50$ of the volume. After
$O(n\log\kappa)$ rejections the polytope cannot contain an
$\varepsilon$-ball. This yields $T+nQ=O(n^3\log\kappa)$. Combining the
two constructions and Theorem~\ref{det:lower} proves the assertion.
\end{proof}

After scaling to $R=1$, the numerical labels in both trees need only
$O(\log\kappa)$ bits per scalar, excluding control-flow addresses.
The numbers of nodes are at most
$\exp(O(n^2\log^2\kappa))$ and $\exp(O(n^2\log n\log\kappa))$,
respectively, by counting rounded directions at each of the
$O(n\log\kappa)$ levels. In particular, the first construction achieves
$o(n^3\log\kappa)$ when $\log\kappa=o(n)$ by exploiting free preprocessing.
The cost of constructing these trees is outside the online bound.

\subsection{A consequence for a small set of random tapes}\label{det:tapes}

A separate application of Theorem~\ref{det:lower} to each tape may give
inconsistent answers at a common query. For a small number of tapes we
can divide the block budget among them and maintain one table throughout.

\begin{corollary}[Successive simulations]\label{det:finite}
Assume the conditions on $n,\ell$ of Theorem~\ref{det:lower} and let
$J=\lfloor d\ell/64\rfloor$. Suppose a randomized solver succeeds with
probability at least $2/3$ on every fixed instance, and a set of $t\le J/2$
tapes carries probability at least $1/2$. On one fixed instance,
\[
              \mathbb E[T+nQ]=
              \Omega\big(n^2\ell\min\{n,\ell\}/t\big).
\]
\end{corollary}

\begin{proof}
Start each selected execution afresh, keeping the same table and candidate
body. Allocate $\lfloor J/t\rfloor$ blocks per tape and abandon a tape at
termination. Any terminal event in its budget gives a failure on every
surviving instance. The total number of blocks is at most $J$, so the table
and volume bounds remain valid. Complete one final fixed oracle. Successful
tapes among the selected ones have probability mass at least
$1/2-1/3=1/6$ on this instance and must have paid the allocated cost.
\end{proof}

\section{Randomized arithmetic lower bounds for one fixed map}\label{app:rand}

The common table in Corollary~\ref{det:finite} permits several tapes to share a hard
input, at a cost proportional to the number of tapes. We now draw a ball and a
separation map before observing the solver's tape. The map uses a sequence of
tests at each geometric scale. Returning to an old scale can reveal information
about a later one, so we account for these returns even after very unlikely
transcripts. A separate construction improves the bound when a small number of
tapes carry substantial probability.

\begin{theorem}[Proposed bound for unrestricted randomness]\label{rand:arbitrary}
In the model of Section~\ref{det:model}, suppose a solver succeeds with
probability at least $2/3$ on every fixed input. For sufficiently large $n$ and
$\ell\ge\ell_0(n)$, some closed ball of radius $\varepsilon$ and one fixed
separation map for it satisfy
\[
  \mathbb E[T+nQ]=\Omega\!\left(
      \frac{n^{7/3}\ell}{(\log n)^{4/3}}\right).
\]
If $\mathbb E Q\le A n\log\kappa$ on every input for fixed $A$, some such
input satisfies
\[
  \mathbb E T=\Omega_A\!\left(\frac{n^{5/2}\ell}{\log n}\right).
\]
These expectations are over the solver's tape. Different inputs may witness
the two bounds.
\end{theorem}

We take $d=2\lfloor n/4\rfloor$ and normalize $R=1$, so that
$\varepsilon=e^{-\ell}$. Scaling the queries, replies and output costs
$O(n(Q+1))$ steps, which is absorbed in either conclusion. We may take
$\ell_0(n)\ge\log n$. The dependence on $n$ is nonquantitative and the
threshold may depend on the scalar model. In particular, the argument below
does not justify taking $\ell=n$.

\subsection{Drawing the ball and its oracle}\label{rand:draw}

Write $w=(x,y,*)$ with $x,y\in\mathbb R^d$, using the remaining coordinates
for padding. Fix a matrix $M$ with $\|M\|_{\mathrm{op}}\le 1$ from the full-measure
set specified in Lemma~\ref{rand:rank} below. A normal of the form
$(-M^\top b,b,0)$ is orthogonal to the graph of $M$. Our cuts perturb this
normal by a vector of size proportional to $\eta=\varepsilon^{1/4}$ in the
first block. Even with preprocessing, using the perturbation to choose the
next query will have an arithmetic cost.

Let $D_d=\log d$ and choose an integer $d\le N\le d^{4/3}/D_d^{4/3}$.
For small positive constants $c_0,c_1,c_2$ put
\begin{equation}\label{rand:parameters}
 k=\lfloor c_0d\rfloor,\qquad
 \gamma^2=\frac{c_1}{\sqrt N\,D_d},\qquad
 t=\lfloor c_2 d^2\gamma^2\rfloor,\qquad
 q=\lfloor c_2d\gamma^2/D_d\rfloor .
\end{equation}
Here $N$ limits weighted visits to a scale in the analysis, $k$ counts the
tests (called gates) at that scale, and $t,q$ are work and query budgets for
one gate. All three integer budgets in~\eqref{rand:parameters} diverge.

\paragraph{Scales.}
Set $\lambda=1/100$, $S=\lfloor\ell/(2\log 100)\rfloor$ and
$r_s=\lambda^{s-1}/(16\sqrt d)$ for $1\le s\le S$.
Draw independent standard Gaussian vectors $X_s$ conditioned on
$\|X_s\|\le 2\sqrt d$. Define
\[
 P_0=0,\qquad P_s=\sum_{j=1}^s r_jX_j,\qquad
 V_s=\sum_{j=s}^S\lambda^{j-s}X_j,\qquad P_S=P_{s-1}+r_sV_s.
\]
We have $\|V_s\|<2.03\sqrt d$, $\|V_s-X_s\|<0.021\sqrt d$, and
$r_S\ge\sqrt{\varepsilon}/(16\sqrt d)$. The ball centered at
$(P_S,MP_S,0)$ with radius $\varepsilon$ lies inside the box. A point
\emph{matches} level $s$ if $\|x-P_s\|\le 0.1r_s\sqrt d$. Every point of
the ball matches every level by the tail estimate and $\varepsilon=o(r_S)$
as $\ell\to\infty$ at fixed $d$.

\paragraph{Flags and private tests.}
Independently draw $g_{si}\sim N(0,I_d/d)$ and $b_{si}\sim N(0,I_d)$
for all $s$ and $1\le i\le k$. In lexicographic order, let
$\mathcal H_{si}$ consist of $X_{<s}$ and all earlier Gaussian pairs and
flags. With $a=1/100$ put
\begin{equation}\label{rand:flags}
 c_{si}=\mathbb E[V_s\mid\mathcal H_{si}],\qquad
 A_{si}=\mathbf 1\{g_{si}^{\top}(V_s-c_{si})>a\}.
\end{equation}
Choose a measurable version with norm at most $2.03\sqrt d$, set to zero on
undefined histories. Only the distribution of the input enters this
recursion. A gate is enabled if $A_{si}=1$, $\|g_{si}\|\le 2$ and
$\|b_{si}\|\le d$. Other gates are skipped.

Fix a finite $\rho$-net $\mathcal U$ of the unit sphere, $\rho=d^{-5}$.
Use a nearest point with ties broken by index, and a fixed default at zero.
Independently sample $U_{siu}$ uniformly on $[0,1]$ for every
$(s,i,u)$ with $u\in\mathcal U$. Put
\[
 H=\frac{a}{2\gamma},\qquad p=\lceil D_d\rceil,\qquad
 B_0=10\cdot 2^p D_d,\qquad F(z)=\exp\{-B_0(1-z/H)_+^p\}.
\]
Thus $F(z)=1$ for $z\ge H$, and $F(z)\le d^{-10}$ for $z\le H/2$.
The table is sampled once, so every visit to the same key gives the same
test outcome.

\paragraph{Separation rule.}
Write $w'=(x',y',*)$ for the variable of a returned halfspace.

\begin{enumerate}
\item If $|(y-Mx)_l|>10\varepsilon$ for some $l$, take the first such $l$
and the sign $\xi$ of the residual. Return
$\xi(y'-Mx')_l\le 3\varepsilon$. This normal has norm at most two and
the residual vanishes at the center.
\item If all levels match, use exact separation from the ball, accepting
members. Otherwise let $s$ be the first mismatch. Scan the enabled gates
of level $s$ in order. At gate $i$ write $(g,b,c)=(g_{si},b_{si},c_{si})$,
$z_0=P_{s-1}+r_sc$ and $w_0=(z_0,Mz_0,0)$. Round the direction of
$x-z_0$ to $u\in\mathcal U$. Pass this gate if
\begin{equation}\label{rand:tests}
   g^\top u>\gamma/2
   \qquad\text{or}\qquad
   U_{siu}\le F\big(u^\top(V_s-c)\big).
\end{equation}
Use the private second test only when the first fails. If both fail, return
\begin{equation}\label{rand:plane}
 B^\top(w'-w_0)\ge a\eta r_s/4,\qquad
 B=(-M^\top b+\eta(g-\gamma u),b,0).
\end{equation}
\item If the scan reaches the end, return
\[
   \frac{(P_s-x)^\top(x'-P_s)}{\|P_s-x\|}\ge -0.05r_s\sqrt d .
\]
This excludes the mismatch and retains the ball by the tail estimate.
\end{enumerate}

To verify~\eqref{rand:plane}, the failed first test and $\rho=o(\gamma)$ give
$(g-\gamma u)^\top(x-z_0)\le 0$. Indeed the change in the $g$ projection
is at most $2\rho$ and the inner product of the two unit directions is at
least $1-\rho^2/2$. Thus
$B^\top(w-w_0)\le 10d^{3/2}\varepsilon<a\eta r_s/4$.
Failure of the second test forces $u^\top(V_s-c)<H$. At the center of the
ball the left side exceeds $\eta r_s(a-\gamma H)=a\eta r_s/2$ by the flag.
Since $\|B\|\le 3d$ and $3d\varepsilon<a\eta r_S/4$ at high precision,
the whole ball survives. The construction specifies a map on every point
with no dependence on query history or on the solver's tape.

\subsection{Information obtained by returning to a test}\label{rand:information}

Fix a level $s$ and write $Y=(X_s,\ldots,X_S)$. Condition on $X_{<s}$,
the pairs through a prescribed gate of scale $s$, and their flags.
Once earlier flags are fixed, each next flag restricts $Y$ to a halfspace.
The conditional density is proportional to $e^{-\|Y\|^2/2}$ times a
log-concave function.

For a fresh key at $j\le s$ and a direction fixed given the past, the
conditional probability of private passage given $Y$ is
$f(Y)=F(u^\top(V_j-c_{ji}))$. Both $f$ and $1-f$ are log-concave.
For the latter, on $v=1-z/H>0$, concavity of
$\log(1-\exp(-B_0v^p))$ follows by differentiation from
$(p-1)(1-e^{-w})\le pw$ for $w=B_0v^p$. Extend the likelihood by zero
for $v\le 0$. Hence observing either outcome preserves the density form.
We record outcomes of all inspected keys, keeping the uniform samples
themselves hidden. Repeat tests then carry no further information.

\begin{lemma}[Information in a scan]\label{rand:scan}
Given this history, a scan at level $j\le s$ whose other decisions use only
the conditioned data and the recorded outcomes conveys at most
$C\gamma^2D_d^2\lambda^{2(s-j)}$ nats of conditional information about $Y$.
The bound also applies to a scan stopped at the prescribed gate.
\end{lemma}
\begin{proof}
For the current conditional law $\nu$ put
$\operatorname{Ent}_\nu(f)=\mathbb E_\nu[f\log f]-
(\mathbb E_\nu f)\log(\mathbb E_\nu f)$. The logarithmic Sobolev
inequality for a unit strongly log-concave law
\citep[Proposition~10.1(e)]{randSW} gives, for a fresh outcome $O$,
\[
 I_\nu(Y;O)=\operatorname{Ent}_\nu(f)+\operatorname{Ent}_\nu(1-f)
 \le C\mathbb E_\nu\frac{\|\nabla f\|^2}{f(1-f)}.
\]
Apply the inequality to square roots with a positive regularization and
pass to the limit. To allow hard constraints, close strict halfspaces
modulo null sets and approximate the additional convex potential by its
Moreau envelopes followed by smooth convolution. These approximations
have a common lower bound, so dominated convergence against the Gaussian
applies for bounded smooth tests. The same inequality applied to
exponentials, followed by integration of the log moment bound, gives
$\Pr_\nu\{v^\top(Y-\mathbb E_\nu Y)\ge z\}\le
\exp(-cz^2/\|v\|^2)$ for $z>0$ and $v\ne 0$.

For $w=B_0(1-z/H)_+^p$ we have
\[
 \frac{F'(z)^2}{F(z)(1-F(z))}
  =\frac{p^2B_0^{2/p}}{H^2}\frac{w^{2-2/p}}{e^w-1}
  \le C\gamma^2D_d^2(1-F(z))^{1-2/p}.
\]
Use the continuous value zero at $w=0$, $B_0^{2/p}=O(1)$ and split at
$w=1$. The squared gradient of the scalar argument with respect to $Y$ is
at most $\lambda^{2(s-j)}/(1-\lambda^2)$.

Given the history before the scan, let $\alpha_i$ be the probability of
inspecting a new key and rejecting there at position $i$. Use zero on
paths without a new test. By concavity of the power $1-2/p$, the expected
information at $i$ is at most
$C\gamma^2D_d^2\lambda^{2(s-j)}\alpha_i^{1-2/p}$. At most one test rejects,
so $\sum_i\alpha_i\le 1$ and
$\sum_i\alpha_i^{1-2/p}\le k^{2/p}=O(1)$. The chain rule gives the claim.
\end{proof}

We will use the following change of measure. Suppose an event has
probability at most $v<1$ under the product of two marginals whose
mutual information under the true law is $I$. Data processing for the
event indicator and the binary entropy bound give
\begin{equation}\label{rand:event}
 \Pr\{\text{event}\}\le\frac{I+\log 2}{\log(1/v)}.
\end{equation}
The same formula holds for a product conditional on common side
information, averaged over that information, using conditional mutual
information.

\begin{lemma}[Flags]\label{rand:flagcost}
Given $X_{<s}$ and the Gaussian pairs through level $s$, the conditional
entropy of all flags through $s$, averaged over the conditioning data, is
$O(k)$ uniformly in $s,S$. Each gate is enabled with probability at least
$0.47$ for sufficiently small $c_0$ and large $d$.
\end{lemma}
\begin{proof}
Level $s$ costs at most $k\log 2$. At $j<s$ predict each flag by replacing
$V_j$ in~\eqref{rand:flags} by
$V_j^{<s}=\sum_{l=j}^{s-1}\lambda^{l-j}X_l$, using the true preceding
flags. For $h=s-j$ the omitted inner product has second moment at most
$5\lambda^{2h}$, since the current $g_{ji}$ is independent of the digits.
Its absolute value exceeds $\lambda^{h/2}$ with probability at most
$5\lambda^h$. Conditional on the digits and previous pairs,
$g_{ji}^\top(V_j^{<s}-c_{ji})$ is centered Gaussian, possibly degenerate.
Its probability of lying within $\lambda^{h/2}$ of $a>0$ is at most
$C_a\lambda^{h/2}$ by the uniform Gaussian density bound away from zero,
increasing $C_a$ for the first few $h$. The unconditional prediction
error is therefore $O_a(\lambda^{h/2})$. Its binary entropy bounds the
conditional flag entropy by $O_a((h+1)\lambda^{h/2})$. Summation by the
chain rule proves the first assertion.

Given $X_{<s}$, the information in $\mathcal H_{si}$ about $Y$ is now at
most $Ck$. Under conditional independence of $Y$ and the earlier flags
and pairs, for any fixed $c$,
\[
   \Pr\{\|V_s-c\|\le\sqrt d/2\}\le e^{-c_*d}.
\]
Condition on $X_{>s}$. A Gaussian gives a centered ball maximal mass among
its translates, the lower tail at $\sqrt d/2$ is exponentially small,
and truncation costs at most a factor two. By~\eqref{rand:event}, the
actual probability with $c=c_{si}$ is below $0.01$ for small $c_0$.
Outside this event the fresh Gaussian projection has standard deviation
at least $1/2$. Since $a=0.01$ and the norm exclusions cost $o(1)$, the
probability of enablement is at least $0.47$.
\end{proof}

\subsection{Stopping before a successful guess}\label{rand:stop}

Count a proposed output point as one final query. A prefix match through
$s$ means matching every level up to and including $s$. For gate $(s,i)$
run an auxiliary simulation from the beginning with the same tape. Test
levels below $s$ as usual, suppress the match test at $s$, and assign the
query to $s$ if there is no earlier mismatch. Give a query assigned to
$j\le s$ weight $\lambda^{2(s-j)}$, even if the row check settles it.
Stop before the weight would exceed $N$, at termination, or on first
passing position $i$ at $s$ (a skip counts as passage). Record each
admitted point matching through $s-1$ before the row check or any possible
immediate passage. No later position at $s$ supplies a reply.

Within budget this simulation agrees with the actual run up to the first
true prefix match through $s$ or passage. Its weights depend only on
$X_{<s}$ and the queries. In particular we never condition on earlier
failures of the suppressed test. There are at most $N\lambda^{-2(s-1)}$
admitted points. If the solver produces no further point the record ends.

Fix the tape, $X_{<s}$ and the pairs through $(s,i)$, and supply their
flags to the analyst. Every decision and reply now uses these data and the
private test outcomes. In particular, older end-of-list cuts use only
$P_j$ for $j<s$. Lemma~\ref{rand:scan}, summed with deterministic stops
as padding, bounds the additional conditional information about $Y$ by
\begin{equation}\label{rand:visitinfo}
   CN\gamma^2D_d^2 .
\end{equation}

\paragraph{Premature match.}
Take $i=k$ and include all flags through $s$. There are at most $N$
recorded points matching through $s-1$. Given the initial independent
data, separate $Y$ from flags and transcript under the conditional product
law. The probability of any match through $s$ is at most $Ne^{-c_*d}$ by
the small-ball estimate in Lemma~\ref{rand:flagcost}, now at radius
$0.1\sqrt d$. Equations~\eqref{rand:event} and~\eqref{rand:visitinfo}
give an actual probability at most
\[
  \frac{Ck+CN\gamma^2 D_d^2+\log 2}{c_*d-\log N}<0.01,
\]
since $N\gamma^2D_d^2=o(d)$ uniformly and $c_0$ can be taken small.

\paragraph{Passage by a private test.}
For a specific $i$, condition on $\mathcal H_{si}$, the fresh pair and the
tape. Under this law $V_s-c_{si}$ is centered, with subgaussian projections
by the proof of Lemma~\ref{rand:scan}. Under the corresponding conditional
product law separating $Y$ from the new flag and transcript, the chance of
a projection above $H/2$ among the at most $N$ proposed directions at
$(s,i)$ is at most $Ne^{-cH^2}$. Charging $\log 2$ for the new flag,
the actual probability is at most
\[
   \frac{CN\gamma^2D_d^2+2\log 2}{cH^2-\log N}<0.005 .
\]
Here $N\gamma^4D_d^2=c_1^2$ and $c_1$ is sufficiently small. On smaller
projections each new key passes with probability at most $d^{-10}$ given
$Y$ and the past. A repeated key cannot give the first passage.
Thus private passage has probability below $0.01$.

\subsection{How many linear measurements can a short computation use?}

The next lemma treats a bounded family of computations in the small
perturbation limit. Its uniformity in the real parameters is what allows
arbitrary precomputed words.

\begin{lemma}[Rank of limiting tests]\label{rand:rank}
Consider a finite list of polynomials $p_i(a',b,\theta)$ with
$a',b\in\mathbb R^d$ and $h$ shared real parameters $\theta$.
Substitute $a'=-M^\top b+\eta g$ and divide each nonzero polynomial in
$(b,g)$ by its coefficient norm, recording identically zero polynomials
separately. For almost every $M$, every simultaneous coefficient limit
$P_i$ as $\eta\downarrow 0$, with arbitrary varying $\theta$, satisfies
for almost every $b$
\[
 \dim\operatorname{span}\{\nabla_g P_i(b,u): i,\ u\in\mathbb R^d\}
      \le \frac{h}{d-1}.
\]
\end{lemma}
\begin{proof}
Suppose the dimension exceeds the bound on a positive-measure set of
$b$. Choose $r>h/(d-1)$ independent gradients at one $b$, with indices
$i_j$ and arguments $u_j$. The same nonzero minor remains nonzero for
almost every $b$. Choose $d$ linearly independent vectors $b_l$ there.
By openness the $b_l,u_j$ may all be rational. For each of countably many
such choices it suffices to show that the exceptional matrices form a null
set.
Keep the $m\le r$ distinct selected polynomials.

If this failed, some integer $K$ would give a positive-measure
set of $M$ admitting arbitrarily small $\eta>0$ and parameters such that
every selected normalized minor has modulus at least $1/K$. This property
is semialgebraic, so it holds on a bounded open box. At each $M$ in the
box it holds at all sufficiently small scales by one-dimensional
semialgebraicity. Use semialgebraic choice \citep[Chapter~1]{coste} for
the parameters where possible and assign zero coefficient vectors
elsewhere. Write $Q_i$ for the normalized polynomials and $c_i'$ for
their normalizing multipliers.

Every coefficient lies in $[-1,1]$ and is piecewise monotone on each
coordinate line, with a uniform bound on the number of pieces by
semialgebraic cell decomposition. Integrating along lines bounds the
integral of the absolute value of each partial derivative on the box
uniformly in $\eta$. At $\eta=2^{-j}$ summability therefore gives
$\eta D_M Q_i\to 0$ coefficientwise almost everywhere. Fix such an $M$
where all choices are differentiable for every sufficiently late dyadic
scale, possible by semialgebraicity.

Identify matrix derivatives with matrices via the Frobenius product. Let
$W_\eta$ be spanned by the $M$-gradients of the $h$ parameters and the
$m$ multipliers. The chain rule gives
\[
 b\,\nabla_g Q_i(b,u)^\top+\eta D_M Q_i(b,u)\in W_\eta,
\]
since the direct terms through $-M^\top b+\eta u$ cancel. Take a
subsequence on which the coefficients and orthogonal projectors converge.
The limiting space has dimension at most $h+m$ and contains the $dr$
matrices $b_l\nabla_g Q_{i_j}^{\mathrm{lim}}(b_l,u_j)^\top$. These are
independent by the minor bounds and independence of the $b_l$. This
contradicts $dr>h+r$.
\end{proof}

\paragraph{From signs to measurements.}
For fixed $d$ first consider finitely many bounded tree templates with
inputs $(a',b)$ as in Lemma~\ref{rand:rank}. Suppose every path uses at
most $h$ old scalar parameters. Semialgebraic instructions reduce to
polynomial signs by eliminating intermediate variables \citep{coste}.
Fix $M$ generic for every path template. Along any sequence of states
and scales tending to zero, pass to a subsequence with the same tree,
fixed zero patterns and simultaneous convergence of all normalized
coefficients. Nonzero limits vanish on Gaussian-null sets, so for
independent nondegenerate Gaussian $b,g$ the path eventually agrees almost
surely with the limiting path. Use identical limit tests on shared
prefixes.

For almost every $b$, simulate each limiting sign by exposing the
projection of $g$ onto the span of the polynomial's gradients in its
second argument, adding only directions orthogonal to earlier ones. The
polynomial is constant on affine fibers perpendicular to that span, by
integration along lines. Measurable bases follow from the coefficient
vectors of the gradient polynomials in $u$, which span the same space as
their values. Lemma~\ref{rand:rank} bounds the accumulated dimension on
each path by $h/(d-1)$.

Suppose a leaf records at most $v$ unit directions from a fixed finite set.
Add them to the measured span and complete to
$m=\lfloor h/(d-1)\rfloor+v\le d$ orthonormal measurements. Each choice
uses only $b$ and previous readings, leaving an independent spherical
Gaussian in the orthogonal complement. With $g\sim N(0,I_d/d)$ the
readings are independent $N(0,1/d)$, so for any $\tau>0$,
\begin{equation}\label{rand:chi}
 \Pr\{\text{some recorded }u\text{ has }g^\top u>\tau/2\}
 \le \Pr\{\chi_m^2>d\tau^2/4\}
 \le 2^{m/2}e^{-d\tau^2/16}
\end{equation}
in the limiting experiment. The last bound uses the moment generating
function at $1/4$. For sufficiently small $\eta$ the same estimate up
to a factor two holds uniformly over old words. Otherwise take a
violating sequence and apply bounded convergence to the eventually
identical outputs on the subsequence just constructed.

\subsection{Reducing the number of earlier levels}\label{rand:reduce}

There may be arbitrarily many earlier levels even at fixed $d$. We show
how to find the first mismatch before $s$, or determine that there is
none, using bounded tree size for fixed $d$ and any prescribed positive
error tolerance. The path uses only $O(d)$ extra parameters per query.

Set $D_x=\|x-P_{s-1}\|^2$. For $j<s$,
$\|P_{s-1}-P_j\|\le 0.021 r_j\sqrt d$. Thus
$\sqrt{D_x}\le 0.07r_j\sqrt d$ guarantees a match and
$\sqrt{D_x}>0.13r_j\sqrt d$ guarantees a mismatch. At most one index
between these thresholds needs an exact comparison with $P_j$.

At a fixed node $D_x$ is a semialgebraic scalar function of the visible
inputs and the parameters already used, adding $P_{s-1}$. Use a
quantifier-free description of its graph without path guards, extending
partial operations by zero off their domains. At each point of the graph
some defining polynomial in $D_x$ must vanish without being identically
zero there as a univariate polynomial. Otherwise all signs persist on a
vertical interval. If $D_x=0$ all earlier levels match. For $D_x>0$,
cancellation of a largest term gives two nonzero terms whose magnitudes
are within a factor of the polynomial degree. Select such a pair by
semialgebraic tests in the visible variables. For powers $j<l$ and
coefficient polynomials $p'_j,p'_l$ we get
\[
   D_x\asymp \big(|p'_j|/|p'_l|\big)^{1/(l-j)} ,
\]
where the comparability constants depend only on the bounded description.

For the analysis substitute $a'=-M^\top b+\eta g$ in these coefficients.
Outside an event of arbitrarily small probability, the absolute value of
each nonzero polynomial is between fixed positive multiples of its
coefficient norm, uniformly at fixed degree and dimension. Otherwise
a subsequence of unit coefficient vectors would converge to a nonzero
limit polynomial, finite and nonzero almost surely. Identically zero
coefficients cannot be chosen as nonzero terms.

For each selected pair, $D_x$ thus lies in a fixed multiplicative window
about an advice scalar computed from the coefficient norms, except for
the allowed error. Only boundedly many geometric scales meet this window.
Use a single scale value as a parameter and fixed rational powers of $100$
to locate the interval. Encode endpoint cases and the choice of later
wiring discretely. More distant comparisons are automatic, and at most
one ambiguous prefix requires $O(d)$ coordinates. Use a default stop
outside the window. Induct on the original queries. With the earlier
paths fixed, allocate the error for this query across the finitely many
nodes and pairs already produced, using unconditional Gaussian bounds,
then continue to the next query. This gives a bounded tree independently
of $\ell$. All tests use visible inputs. The substitution involving $g$
is used only to justify the advice and error estimate.

\subsection{The cost of passing a gate}\label{rand:pass}

Start immediately before the first inspection of position $(s,i)$, even
if it would be skipped, before a prefix match through $s$. Stop at passage,
a prefix match, $t$ further scalar steps or $q$ additional queries. The
event of first inspection and the state just before it are independent of
the fresh pair conditional on the digits, tape, earlier pairs and earlier
uniform samples. No later gate could have been seen. To bound the joint
probability of enablement and fast passage, force enablement and keep the
unconditioned Gaussian draws.

Guess a label for each reply up to the stopping point, specifying a row
and sign, a gate index within the active level, an end-of-list cut, or a
stop. This takes at most $(Cd)^{q+1}$ strings. On a forced path omit the
match test at $s$ and do not test guessed labels. Determine earlier
mismatches as in Section~\ref{rand:reduce} and otherwise use level $s$.
A row requires only that row. An older gate needs only its stored normal
data, reference point and scale, since rounding to the net is a finite
semialgebraic choice. For the fresh gate the first block
in~\eqref{rand:plane} is $a'-\eta\gamma u$, and its offset uses the
stored $w_0$. Thus the total number of old parameters on a path satisfies
\[
 h\le C_0\big(t+d(q+1)+d\big).
\]
Constants from the program are counted at their uses. The forced path
never needs to test private uniforms, evaluate $Mx$ or read unselected
rows. At the guessed final passage record the direction at the fresh
gate before using any later reply. The true path up to first passage is
included, even for passage on the first query.

Choose the window error below $e^{-d\gamma^2}$ per string. For fixed $d$
the resulting tree templates have bounded complexity independently of
$\ell$. At a node only finitely many wirings of previously used scalar
slots, instructions, net points and relative scale comparisons occur.
The absolute locations in long histories select the data to place in
the slots. A countable intersection over finite template bounds thus
permits a single generic $M$ before choosing any solver or starting
states. In~\eqref{rand:chi} take $v=1$, $\tau=\gamma$. For small $c_2$
and large $d$, $m\le d\gamma^2/32$. Adding the window error and summing
over strings bounds the probability of an enabled fast passage by large
projection by
\[
 (Cd)^{q+1}\left(e^{-d\gamma^2}
                   +2^{1+m/2} e^{-d\gamma^2/16}\right)<0.01 ,
\]
since $(q+1)\log(Cd)\le 2c_2 d\gamma^2+o(d\gamma^2)$. This calculation
uses no conditioning on success or on which string is correct. The
precision threshold follows after fixing $d$, the scalar library, $N$
and the finite reductions. At each $d$ it can cover all finitely many
admissible integer choices of $N$.

\subsection{Charging all levels to the same run}

\paragraph{Proof of Theorem~\ref{rand:arbitrary}.}
Take expectations over both the random instance and the solver. Let $C_s$
be the weight defined in Section~\ref{rand:stop} on the actual run through
the first prefix match through $s$, including that point, or until earlier
termination. Then
\begin{equation}\label{rand:weights}
  \sum_s C_s\le \frac{Q+1}{1-\lambda^2}+S .
\end{equation}
A point with first mismatch $j$ contributes to unfinished levels $s\ge j$
at most the sum of the geometric weights. Each scale additionally counts
at most one finishing point.

For a fixed gate, the probability of success and enablement is at least
$0.47-1/3$. Subtract at most $0.01$ each for a premature prefix match,
private passage and fast large projection. On success with $C_s\le N$,
absence of these errors implies passage before the first prefix match
through $s$. Indeed an output in the ball matches every level, and the
two capped simulations agree with the run until their stopping events.
If a scan has passed the list, it has passed every enabled gate in it.
The gate must therefore cost $t$ steps or $q$ additional calls between
first inspection and first passage.

These intervals are disjoint up to endpoints. A later position cannot
be inspected before the earlier one passes, and the next level cannot
be inspected before the current prefix matches. Count queries excluding
the first and including the last in each interval. Sum the preceding
probability bounds, using $\sum_s\Pr(C_s>N)\le\sum_s\mathbb E C_s/N$
and~\eqref{rand:weights}, to obtain
\begin{equation}\label{rand:charge}
 \frac{\mathbb E T}{t}
 +\frac{\mathbb E Q+1}{q}
 +\frac{k}{N}\left(\frac{\mathbb E Q+1}{1-\lambda^2}+S\right)
 \ge 0.10Sk .
\end{equation}

If $\mathbb E Q\le An\log\kappa$ on every instance, set $N=\lceil B_A d\rceil$
for sufficiently large fixed $B_A$. Since $kq/N\to\infty$, the last two
terms together are at most $0.05Sk$ for large $d$. Consequently
$\mathbb E T=\Omega(Skt)=\Omega_A(d^{5/2}\ell/D_d)$.
With unrestricted calls take $N=\lfloor d^{4/3}/D_d^{4/3}\rfloor$.
Then $kq=\Theta(N)$ and $t=\Theta(dqD_d)$. Equation~\eqref{rand:charge}
forces either $\mathbb E T=\Omega(Skt)$ or $\mathbb E Q=\Omega(SN)$.
Both imply the asserted bound on $\mathbb E[T+nQ]$. Averaging selects a
single fixed input in each case. \jmlrQED

\subsection{A common table for a limited number of tapes}\label{rand:limited}

\begin{theorem}[Proposed bound for a concentrated tape distribution]\label{rand:finite}
Under the assumptions of Theorem~\ref{rand:arbitrary}, suppose a set of
$m\le\exp(d^{3/4})$ tapes has total probability at least $1/2$. For
sufficiently high precision, some fixed ball and map satisfy
\[
  \mathbb E[T+nQ]=\Omega\!\left(\frac{n^3\ell}{\log(2mn)}\right).
\]
Under the additional uniform bound $\mathbb E Q\le An\log\kappa$, some
fixed ball and map satisfy
\[
  \mathbb E T=\Omega_A\!\left(\frac{n^3\ell}{\log(2m)}\right).
\]
Here a tape specifies the randomness of the entire run.
\end{theorem}

We construct a distribution of inputs tailored to the solver. Jointly
simulate the $m$ selected deterministic programs to build a table of
answers. At the end complete the map by exact separation outside the
table, then draw the actual solver tape independently. All committed
prefixes will be reproduced by this fixed map.

\paragraph{Private observations.}
Take $M$ generic as in Lemma~\ref{rand:rank}, now with
$\|M\|_{\mathrm{op}}\le 1/\sqrt d$. Draw $X$ standard Gaussian conditioned on
$[-1/4,1/4]^d$ and take the ball of radius $\varepsilon$ centered at
$(X,MX,0)$. Given the private history of the construction, $X$ has law
$N(\mu,\sigma^2 I_d)$ restricted to a convex set. Initially $\mu=0$ and
$\sigma=1$. Before each attempt, while
$\operatorname{tr}\operatorname{Cov}(X)<d\sigma^2/2$, privately observe
$X+\sigma G$ with independent standard Gaussian noise $G$. Completing the
square replaces $\sigma$ by $\sigma/\sqrt 2$ and $\mu$ by the average
of its old value and the observation. Stop and extend the table immediately
if $\sigma<\varepsilon^{1/4}$.

At an attempt put $c=\mathbb E X$ under the current conditional law and
$Z=X-c$. Then
\begin{equation}\label{rand:posterior}
 \mathbb E e^{v^\top Z}\le e^{\sigma^2\|v\|^2/2},\qquad
 \operatorname{Cov}(X)\preceq\sigma^2 I_d,\qquad
 \mathbb E\|Z\|^4\le C d^2\sigma^4.
\end{equation}
For the first inequality complete the square. The log Gaussian mass of
the restricting convex set is concave as a function of its mean by
Pr\'ekopa's theorem \citep[Theorem~3.3]{randSW}. Its gradient at $\mu$
is $(c-\mu)/\sigma^2$, so the tangent bound cancels the centering term.
Differentiate the moment bound at zero for the covariance inequality and
integrate coordinate tails for the fourth moment. Since
$\mathbb E\|Z\|^2\ge d\sigma^2/2$, the second moment inequality applied
to $\|Z\|^2$ gives $\Pr\{\|Z\|\ge\sqrt d\,\sigma/2\}\ge c_*>0$.

\paragraph{One decision for all programs.}
Draw a fresh $g\sim N(0,I_d/d)$ for the whole attempt. Simulate each
unfinished program from its current state for up to $t_*$ steps or $q_*$
queries, stopping earlier on termination or blockage. Count proposed
point outputs as queries. Use the same frozen old table for every
program. At a new point $w$ round the direction of $x-c$ to $u$ as
before. If $g^\top u>\gamma_*/2$, block the program immediately before
that query, leaving the query or output pending.

Otherwise draw an independent standard Gaussian $b_w$ on first use of
each distinct new point, shared among all programs visiting it.
Choose $\beta_w=\pm b_w$ using the first sign with
$\beta_w^\top(y-Mx)\le 0$. Propose
\[
 B^\top(w'-(c,Mc,0))\ge a\eta\sigma/4,\qquad
 B=(-M^\top\beta_w+\eta(g-\gamma_*u),\beta_w,0).
\]
The blockage decision and the proposal agree on every repetition.

Discard the attempt if $\|g\|>2$ or any $\|b_w\|>d$. Otherwise test
$g^\top Z>a\sigma$, followed in a fixed order by
$u^\top Z\le a\sigma/(2\gamma_*)$ for every proposed cut. Record the
first failure or complete passage. If any test fails, commit no replies
or program progress. On complete passage append all proposed answers to
the table and commit every simulated prefix. By the sign choice and
net estimate the query lies on the nonpositive side, whereas the ball
center gives a left side greater than $a\eta\sigma/2$. The radius costs
at most $3d\varepsilon<a\eta\sigma/4$. Thus every committed reply is
valid, including those before a blockage. Conditional on the past and
the independent draws, all simulated queries are fixed before the
private tests. Each recorded label imposes only halfspace restrictions
on $X$. This proves the asserted conditional law by induction.

For a fixed integer $B_*\ge 2$ and small constants $b_0,b_1>0$, set
$t_*=\lfloor b_1d^2\gamma_*^2\rfloor$ and take
\[
\begin{array}{lcc}
 & \gamma_*^2 & q_*\\
 \text{unrestricted calls} & b_0/\log(2md) & \lfloor b_1d\gamma_*^2\rfloor\\
 \text{query budget} & b_0/\log(2mB_*) & B_*
\end{array}
\]
The probability of $g^\top Z>a\sigma$ over $X,g$ is at least an absolute
$p_0>0$ by the preceding second moment bound. For fixed draws each of
the at most $mq_*$ later tests fails with probability at most
$\exp(-a^2/(8\gamma_*^2))$ under the pre-attempt law by
\eqref{rand:posterior}. Choose $b_0$ so these probabilities sum to less
than $p_0/8$ and each is bounded by $(2md)^{-4}$ or $(2mB_*)^{-4}$,
respectively. The conditional entropy of the first-failure label is then
$O(1)$, including the first binary test and complete passage. Norm discards
cost $o(1)$ in probability by Gaussian tails even after summing over all
$mq_*$ points.

\paragraph{Marginal law of one program.}
Fix an active program and condition on the past before the new draws.
To estimate its probability of blockage we may simulate it first. To see
this, preallocate $mq_*$ independent Gaussian vectors in order of first
use. For fixed $g$ and any realized simulation, reorder the programs so
the specified one runs first. Permute the vectors to assign the same
vector to each distinct query point in the new order, keeping unused
slots in order. Each program follows its original trajectory because
answers at its points are unchanged. Reversing the schedule inverts this
map. It is a measurable bijection acting by coordinate permutation on
each of finitely many pieces and preserves product Gaussian measure.
The joint decision to commit follows all simulations.

Ignore blockage for now and mark every direction at a new visit within
the budgets. Preallocate $q_*$ independent Gaussian vectors for distinct
new points, including unused draws. Force a sign for each vector without
testing it. For each fixed sign string the signed vectors $\beta_j$ are
independent standard Gaussians. Write
\[
 b=q_*^{-1}\sum_{j=1}^{q_*}\beta_j,\qquad
 D_j=\beta_j-b,\qquad a'=-M^\top b+\eta g.
\]
The deviations are independent of $(b,g)$. Conditional on them,
$(a',b)$ has a density. The first block of a new normal is
$a'-M^\top D_j-\eta\gamma_*u$. We may take $D_j,M^\top D_j$ as old
parameters.

\paragraph{Visits to the old table.}
Along a fixed finite computational path each query is a bounded-complexity
semialgebraic function of the visible inputs $(a',b)$. For any fixed old
point, equality on a set of positive measure requires equality on an open
set. The set of values of the query function whose fibers have interior
is semialgebraic by quantifier elimination and countable because the
interiors are disjoint open sets. Hence it is finite, with a uniform
bound from cell decomposition. Determine by semialgebraic tests whether
the function is locally constant and, if so, the index of its value in
the lexicographically ordered list of such values. Boundaries of the
relevant fibers are null. Discrete wiring now determines which values
correspond to old points. A selected answer adds $O(d)$ parameters,
independently of table size. This reduction applies recursively, using
equality tests against earlier query wires for repetitions within the
attempt.

Thus the rank argument applies to a bounded tree with
$h=O(t_*+dq_*+d)$ old parameters, including scales involving $\eta$.
Include every marked direction in the measured span, adding at most $q_*$
dimensions. One forced string reproduces the trajectory up to its first
blockage. Summing~\eqref{rand:chi} over the sign strings, with the factor
two for sufficiently high precision, bounds the probability of blockage by
\[
  2^{q_*+1}2^{(\lfloor h/(d-1)\rfloor+q_*)/2}
         e^{-d\gamma_*^2/16}=o(1).
\]
Here $d\gamma_*^2\gtrsim d^{1/4}$ for fixed $B_*$ and $b_1$ is sufficiently
small. This is a marginal estimate for each program, with no union bound
over the $m$ programs.

\paragraph{Paying for private observations.}
At the realized private history $\mathcal H$, let $h_{\mathrm{diff}}$ denote
differential entropy of the corresponding conditional law and put
\[
  \Delta=\frac d2\log(2\pi e\sigma^2)
      -h_{\mathrm{diff}}(X\mid\mathcal H).
\]
This is nonnegative by~\eqref{rand:posterior} and Gaussian maximum entropy
\citep{randTulsiani}. Initially it is $O(d)$ since the initial distribution
is a product of truncated normals. Each attempt raises $\Delta$ in
conditional expectation by at most a constant. The simulation draws are
independent of $X$ given the history, and only the recorded label costs
information. A private observation decreases $\Delta$ in conditional
expectation by at least
\[
 \frac d2\log 2-I(X;X+\sigma G\mid\mathcal H)
    \ge\frac d2\big(\log 2-\log(3/2)\big).
\]
Indeed the observation has covariance trace below $3d\sigma^2/2$.
Apply Gaussian maximum entropy at this trace and subtract the entropy
of the noise.

Stop after $J=\lfloor b_2d\ell\rfloor$ attempts or upon the scale switch
$\sigma<\varepsilon^{1/4}$. Summing conditional drifts gives
$O(1+J/d)$ expected observations. The switch needs more than
$\ell/(2\log 2)$ observations, so Markov's inequality bounds its
probability by $1/100$ for small $b_2$ and large $\ell$.

\paragraph{Proof of Theorem~\ref{rand:finite}.}
While a selected program remains active, the conditional probability of
a committed attempt reaching a budget or terminal event is at least an
absolute $p_*>0$. Subtract the marginal blockage probability from the
commitment bound without conditioning the draws on commitment. Count
unused attempts after the switch or that program's termination as progress
for this estimate. By successive conditioning its progress count dominates
$\operatorname{Binomial}(J,p_*)$. The probability of fewer than $p_*J/2$
such attempts is below $1/100$ for large $J$.

Draw the actual tape independently. With probability at least
$1/2-1/3-2/100>0.14$ it is selected, successful, experiences no switch and
meets the progress bound. A committed termination would be unsuccessful
since point outputs were tested and rejected and the ball has radius
$\varepsilon$. Thus on this event
\[
   \frac{T}{t_*}+\frac{Q+1}{q_*}\ge p_*J/2 .
\]
In the unrestricted case $t_*=\Theta(dq_*)$, giving the first assertion by
averaging. Under the uniform query budget choose $B_*$ large enough in
terms of $A$ that $\mathbb E[(Q+1)/B_*]\le 0.01p_*J$. The entropy and
progress constants are uniform in this choice for sufficiently large $d$.
Taking expectations yields
$\mathbb E T=\Omega_A(Jt_*)=\Omega_A(n^3\ell/\log(2m))$ on some fixed
completed map. \jmlrQED

\subsection{The remaining gap}\label{rand:gap}

The fixed map in Theorem~\ref{rand:arbitrary} can have an enormous private
table. Its evaluation cost is outside the model. For $N$ weighted visits,
the information estimate is $O(N\gamma^2\log^2 d)$, which must be small
relative to $H^2=\Theta(\gamma^{-2})$. The resulting balance
$N\gamma^4\log^2 d=O(1)$ allows only $\Theta(d^{3/2}/\log d)$ steps per
gate when $N=\Theta(d)$. The simultaneous construction avoids this
particular loss but pays for the number of proposed cuts across tapes.

One obstruction to a simpler per-query correction can be seen with
independent $g\sim N(0,I_d/d)$ and $Z\sim N(0,I_d)$. Normalize the projection
of $g$ onto its first $m=\lfloor\alpha d\rfloor$ coordinates to a vector $w$,
where $0<\alpha<1/2$ is fixed. For $u_j=(w+e_{m+j})/\sqrt 2$, $1\le j\le m$,
with probability tending to one every $g^\top u_j\ge\sqrt\alpha/3$, whereas
\[
 \max_j u_j^\top Z=\frac{w^\top Z+\max_j Z_{m+j}}{\sqrt 2}
       \longrightarrow+\infty\quad\text{in probability}.
\]
Both conclusions persist given $a\le g^\top Z\le 2a$, an event of
probability bounded away from zero. Thus some individually corrected
normal $g-(g^\top u_j)u_j$ has negative inner product with $Z$ with
probability tending to one. This rules out that correction alone.
Whether one fixed map can force cubic dependence on dimension for
unrestricted randomness under the optimal query budget remains open.

\section{Certificates and other oracle models}\label{app:extensions}

The centering equation in Section~\ref{sec:method} gives weights on all
previous cuts. We first use these weights to certify an answer. We then
examine which parts of the comparison argument in Appendix~\ref{app:tasks}
survive errors in the oracle. A direction error in the ball problem costs a single additive
term, whereas the smooth reduction extrapolates from the query point and
can amplify an error.

\subsection{Weights from the barrier}

For an active cut at a point $x$ with positive slacks, set
\[
 \pi_i=\frac{\sigma_i+c-\nu\psi'(e_i(x))}{s_i(x)}.
\]
At deletion freeze the coefficient at $(c-\nu\psi'(e_i))/s_i$, evaluated
at the deletion point. This is the coefficient of $-a_i$ in the slope of
the retained tangent. Since $\nu=c/4$, $|\psi'|\le 1$ and
$0\le\sigma_i\le1$, the active numerators lie in $[3c/4,1+5c/4]$ and
the frozen numerators are at least $3c/4$.

For Lipschitz minimization, let $\mathcal I$ index the objective cuts,
$a_i=-g_i/\|g_i\|$ with $g_i\in\partial f(x_i)$ nonzero, and
$\mathcal D$ the domain cuts, $a_i=-x_i/\|x_i\|$ with $\|x_i\|>D$.
Differentiation of~\eqref{eq:phi} gives
\[
 v:=\sum_{i\in\mathcal I\cup\mathcal D}\pi_i a_i
   = \lambda x-\nabla\Phi(x)
   =-\sum_{i\in\mathcal I}\frac{\pi_i}{\|g_i\|}g_i
       +\sum_{i\in\mathcal D}\pi_i a_i.
\]
Thus the center satisfies a dual averaging equation
\citep{extNesterov09}. The barrier chooses the weights implicitly through
the slacks. The residual is available even when centering is approximate.

\begin{proposition}[Accuracy certificate]\label{ext:certificate}
Put $P_0=\sum_{i\in\mathcal I}\pi_i/\|g_i\|>0$,
$p_i=\pi_i/(P_0\|g_i\|)$ for $i\in\mathcal I$, and define
\[
 \bar x=\sum_{i\in\mathcal I}p_i x_i,\qquad
 \Gamma=D\|v\|+\sum_{i\in\mathcal I}
          \frac{\pi_i}{\|g_i\|}\langle g_i,x_i\rangle
            + D\sum_{i\in\mathcal D}\pi_i .
\]
Then $\bar x\in B(0,D)$ and
\[
 \sum_{i\in\mathcal I}p_i f(x_i)-\Gamma/P_0
 \ \le\ f_*\ \le\
 \max\bigl\{f(\bar x),\min_{i\in\mathcal I}f(x_i)\bigr\}
 \ \le\ \sum_{i\in\mathcal I}p_i f(x_i).
\]
\end{proposition}

\begin{proof}
For $u\in B(0,D)$ the subgradient inequalities give
\begin{align*}
 \sum_{i\in\mathcal I}\frac{\pi_i}{\|g_i\|}\bigl(f(x_i)-f(u)\bigr)
 &\le \sum_{i\in\mathcal I}\frac{\pi_i}{\|g_i\|}
                    \langle g_i,x_i\rangle
       +\langle v,u\rangle-\sum_{i\in\mathcal D}\pi_i\langle a_i,u\rangle\\
 &\le\Gamma .
\end{align*}
Take $u=y_*$ and divide by $P_0$. Convexity of the ball and of $f$
gives the other assertions.
\end{proof}

This is an accuracy certificate in the sense of
\citet{extNOR10} and \citet{extGGD25}. When a cut is deleted its contribution to
each sum can be stored in a running total. Evaluating the remaining
sums over $O(n)$ rows costs $O(n^2)$ operations. The iteration theorem
guarantees a good query. Whether these particular weights achieve
$\Gamma/P_0\le\delta$ by the same deadline remains open.

\paragraph{Lifted objective.}
Write $x=(z,t)$, $o=(y_0,o_t)$, $U=LD^2$ and $h=F-t$.
For the smooth cuts $a_i=(-g_i,1)$, the two components of the same
equation read
\[
 \lambda(z-y_0)=-\sum_i\pi_i g_i+\nabla_z\Phi(x),\qquad
 \sum_i\pi_i=\frac{h+A}{h^2}+\frac{t-o_t}{U^2}-\partial_t\Phi(x).
\]
At each insertion the margin calculation in~\eqref{eq:margin} gives
$f_*\ge m_i+\langle g_i,y_*-y_0\rangle$, where
\[
 m_i=t_i+\frac{h_i}{2}+\frac{\|g_i\|^2}{2L\theta_i}
                 +\langle g_i,y_0-z_i\rangle .
\]
For $\sum_i\pi_i>0$, averaging and minimizing the linear term over
$B(y_0,D)$ gives the computable bound
\[
 f(y)-f_*\le F-
 \frac{\sum_i\pi_i m_i-D\|\sum_i\pi_i g_i\|}{\sum_i\pi_i}.
\]
It uses the actual weights, so it remains valid at an approximate center.

\subsection{Inexact subgradients and stochastic batches}

\begin{proposition}[Inexact Lipschitz minimization]\label{ext:inexact}
On $B(0,D)$ suppose the oracle returns a vector $\tilde g$ and value
$\tilde f(x)$ satisfying, for all $u$ in the ball,
\[
 f(u)\ge f(x)+\langle\tilde g,u-x\rangle-\tau,\qquad
 |\tilde f(x)-f(x)|\le \tau_f .
\]
For $0<\delta<GD$, use the Lipschitz algorithm with these replies and
stop on $\tilde g=0$. Within the original iteration budget it queries a
point of error at most $\delta+\tau$. The query with the lowest recorded
value has error at most $\delta+\tau+2\tau_f$.
\end{proposition}

\begin{proof}
A zero reply certifies error at most $\tau$. Otherwise suppose every
query has error greater than $\delta+\tau$. With $r=\delta/(2G)$ and
$x_c=(1-r/D)y_*$, the ball $B(x_c,r)$ lies in the domain and has values
at most $f_*+\delta$. Every $u$ in it satisfies
$\langle\tilde g,u-x\rangle<0$. Testing $u=x_c-ra$ for
$a=-\tilde g/\|\tilde g\|$ gives $\langle a,x_c-x\rangle>r$.
Domain cuts also preserve the ball. The feasibility comparison now gives
a contradiction. Selecting by recorded values loses at most $2\tau_f$.
\end{proof}

The proof uses the error only at the current cut. In particular,
$\|\tilde g-g\|\le \eta_g$ for some $g\in\partial f(x)$ permits $\tau=2D\eta_g$.
This leads to a batched analogue of the small-dimensional stochastic
cutting-plane methods of \citet{extGZ21} and \citet{extGGE22}.

\begin{corollary}[Independent batches]\label{ext:batch}
Given the past and the current query $x$, draw independent samples
$g+Z$ with $g\in\partial f(x)$. Assume that each noise vector has
conditional mean zero and satisfies $\mathbb E\exp(\|Z\|^2/\sigma^2)\le e$
conditionally, for some $\sigma>0$.
Let $T$ be the iteration budget at accuracy $\delta/2$, and $0<\rho<1$.
For $0<\delta<GD$ use
\[
 b=\max\left\{1,\left\lceil
       \frac{64\sigma^2D^2}{\delta^2}\log\frac{2T}{\rho}
                         \right\rceil\right\}
\]
samples per call. With probability at least $1-\rho$ a point of error
at most $\delta$ is queried in $T=O(1+C_n((GD/\delta)^2))$ iterations.
\end{corollary}

\begin{proof}
For $a>0$, the function $H(u)=\cosh(a\|u\|)$ has Hessian norm at most
$a^2 H(u)$, by the radial and tangential derivative formulas. Taylor's
formula, centering and $H(u+sZ)\le H(u)e^{a\|Z\|}$ for $0\le s\le1$
give
\[
 \mathbb E H(u+Z)\le H(u)\left(1+\tfrac12a^2
       \mathbb E[\|Z\|^2 e^{a\|Z\|}]\right)
 \le H(u)(1+v e^{v/2})\le H(u)e^v,\qquad v=a^2\sigma^2 .
\]
Indeed $a\|Z\|\le(v+\|Z\|^2/\sigma^2)/2$,
$r e^{r/2}\le(2/e)e^r$ for $r\ge0$, and $2\sinh(v/2)\ge v$.
Iterate over a batch and apply Markov's inequality at
$a=s/(2\sigma^2)$ to obtain
\[
 \Pr\left\{\left\|b^{-1}\sum_{j=1}^b Z_j\right\|\ge s\right\}
 \le 2\exp(-bs^2/(4\sigma^2)).
\]
At $s=\delta/(4D)$ the conditional probability is at most $\rho/T$.
A union bound and Proposition~\ref{ext:inexact} conclude the proof.
\end{proof}

Exact values suffice to select the best query. With noisy values one
also needs uniform value estimates and an error allowance for selection.
The $bT$ sample bound concerns a trade-off between parallel samples and
sequential rounds. Aggregating the samples takes $O(nb)$ work per call
in addition to the deterministic updates. Stochastic approximation can
use fewer total samples \citep{extNJLS09}.

\subsection{Smooth objectives with a variable margin}

Let $0<\delta<U/2$, $K=\sqrt{U/\delta}$ and $0<A\le U$. Use the
initialization and lifted method of Appendix~\ref{app:tasks}, now with
$\lambda=C/(D^2/n+A/L)$. The following version of the count isolates
the accuracy needed of each smooth cut.

\begin{proposition}[General margin parameter]\label{ext:general}
Suppose $F_0\le f_*+U/2$. As long as $F>f_*+\delta$, assume each
insertion at $x=(z,t)$ with $a=(-g,1)$ satisfies
\[
 \langle a,x_*-x\rangle\ge\delta/4+\|g\|\sqrt{A/(2L)},
 \qquad x_*=(y_*,f_*+\delta/2).
\]
With the same cap decreases and maintenance rules, the cap reaches
$F\le f_*+\delta$ within
\begin{equation}\label{ext:budget}
 \left\lceil\frac{100C}{\alpha}
       \bigl(1+C_n(U/A)+A/\delta+\log K\bigr)\right\rceil
\end{equation}
iterations. In particular, the exact smooth method satisfies this bound.
\end{proposition}

\begin{proof}
Assume failure through $T$ iterations. At $x_*$ the gap to the current
cap is at least $\delta/2$, and $|f_*+\delta/2-(F_0+A)|\le 2U$.
The quadratic and cap terms together are bounded by
$\lambda D^2/2+2+\log(2K^2)+2A/\delta$,
with $\lambda D^2=C\,n(U/A)/(n+U/A)\le C\,C_n(U/A)$.
For $p\le T$ active rows, the spatial block of
$\Lambda^{-1/2}H(x_*)\Lambda^{-1/2}$ has excess trace at most
$2pL/(\lambda A)$ and the scalar entry is at most $1+16pK^4$.
Using the product of the diagonal block determinants and the arithmetic
mean bound on spatial eigenvalues gives
\begin{align*}
 \tfrac12\log\frac{\det H(x_*)}{\det\Lambda}
 &\le \tfrac n2\log\left(1+\frac{2p}{Cn}
           \left(1+\frac{U}{nA}\right)\right)
       +\tfrac12\log(1+16pK^4)\\
 &\le \tfrac12 C_n(U/A)+\frac{3p}{2C}+\tfrac12\log(1+16CK^4).
\end{align*}
For the second line use $1+s(1+u)\le(1+s)(1+u)$ and
$1+16pK^4\le(1+p/C)(1+16CK^4)$. As $C=10/\alpha$, the endpoint
comparison~\eqref{eq:comparison} yields
\[
 \tfrac{17}{20}\alpha T\le
 \tfrac{C+1}{2} C_n(U/A)+2+\log(2K^2)+2A/\delta
 +\tfrac12\log(1+16CK^4)+4\xi^2/c .
\]
This is impossible at the cutoff~\eqref{ext:budget}, even reserving
one iteration for initialization, since $K>\sqrt2$ and
$\log(1+16CK^4)\le 16C+4\log K$.
Exact cuts have the stronger margin
$\delta/2+\|g\|\sqrt{A/L}$.
\end{proof}

The choice $A=\delta nK/(n+K)$ gives $U/A=K+K^2/n$,
$C_n(U/A)\le 2C_n(K)$ and $A/\delta\le C_n(K)$. Smaller $A$ can
improve the tolerance to errors in the following model
\citep{extDGN14}.

\begin{proposition}[Inexact smooth oracle]\label{ext:smooth-error}
Suppose each query at $q$ returns $\tilde f_q,\tilde g$ with
\[
 0\le f(u)-\tilde f_q-\langle\tilde g,u-q\rangle
      \le \tfrac L2\|u-q\|^2+\tau
       \quad\text{for all }u\in\mathbb R^n .
\]
Assume $f$ is convex and $F_0=\tilde f_{y_0}\le f_*+U/2$ as in
Proposition~\ref{ext:general}. Using the reported pair in the smooth
rule gives $f(y)\le F+\tau$ throughout. On every insertion,
\[
 \langle(-\tilde g,1),x_*-x\rangle\ge
 \frac{\delta}{2}+\frac h2+\frac{\|\tilde g\|^2}{2L\theta}
                   -\frac Ah\tau .
\]
If $A\tau/h\le\delta/4$ on all cut steps before the target cap is reached,
the method attains error at most $\delta+\tau$ within~\eqref{ext:budget}.
\end{proposition}

\begin{proof}
At initialization $f(y_0)-\tau\le F_0\le f(y_0)$. For
$v=q-\tilde g/L$ and $d_0=F-\tilde f_q+\|\tilde g\|^2/(2L)$ the
upper oracle inequality gives $f(v)\le F-d_0+\tau$. Interpolation
with weight $\Delta/d_0$ preserves the asserted cap bound.
The lower oracle inequality at $y_*$ and $y$, together with
$z-q=(A/h)(q-y)$ and $\theta=h/(h+A)$, implies
\[
 \langle\tilde g,z-y_*\rangle+f_*-t
 \ge h+\frac{\tilde f_q-F}{\theta}-\frac Ah\tau
 =h+\frac{\|\tilde g\|^2/(2L)-d_0}{\theta}-\frac Ah\tau .
\]
At a cut $d_0<\theta h/2$. Use $1/\theta\ge A/h$ and the
arithmetic--geometric mean inequality to apply
Proposition~\ref{ext:general}.
\end{proof}

For example, \emph{if} $h\ge\delta$ at every cut while $F>f_*+\delta$, then
$A=\delta K^\chi$, $0\le\chi\le1$, permits
$\tau\le\delta K^{-\chi}/4$ and gives $O(K^{2-\chi})$ iterations
using $C_n(u)\le u$. This conditional trade-off parallels intermediate
gradient methods \citep{extDGN13}. A uniform lower bound on $h$ does
not follow from the observed trajectories in Appendix~\ref{app:experiments}.

\subsection{Exact function values}

\begin{proposition}[Value-only smooth minimization]\label{ext:values}
For a convex $L$-smooth objective on $\mathbb R^n$ with
$\|y_0-y_*\|\le D$, a deterministic algorithm attains error $\delta$
in $O(1+C_n(K))$ iterations. Each uses at most $n+2$ exact function
values and $O(n^2)$ other operations. For $\mu$-strong convexity with
$L/\mu\ge2$ the count becomes $O(1+C_b(K))$ with
$b=\min\{n,\sqrt{L/\mu}\}$.
\end{proposition}

\begin{proof}
The case $\delta\ge U/2$ needs no query. Otherwise use the balanced
choice of $A$ above. At a problem step form $h,\theta$ and
$q=(1-\theta)y+\theta z$ as before. Set
\[
 B_q=\|z-q\|+\|q-y_0\|+D,\qquad
 \Delta_g=\min\left\{\tfrac12\sqrt{L\theta\delta},
                              \frac{\delta}{8B_q}\right\},
 \qquad s=\frac{2\Delta_g}{L\sqrt n}.
\]
The forward differences $\tilde g_i=(f(q+s e_i)-f(q))/s$ satisfy
$\|\tilde g-\nabla f(q)\|\le Ls\sqrt n/2=\Delta_g$. Evaluate
$v=q-\tilde g/(2L)$ and set $d_0=F-f(v)$. If $d_0\ge\theta h/2$
lower $F$ by $\Delta=w\theta h$ and move $y$ toward $v$ with weight
$\Delta/d_0$. Otherwise insert $(-\tilde g,1)$. The cap invariant
$f(y)\le F$ holds by convexity using the exact value $f(v)$.

For the margin, write $e=\tilde g-\nabla f(q)$. Smoothness and
Young's inequality imply
\[
 f(v)\le f(q)-\frac{3\|\tilde g\|^2}{8L}
                    +\frac{\langle e,\tilde g\rangle}{2L}
 \le f(q)-\frac{\|\tilde g\|^2}{4L}+\frac{\Delta_g^2}{2L}.
\]
Testing convexity at $y_*$ and $y$ as above introduces errors of total
size at most $\Delta_g(\|q-y_*\|+\|z-q\|)\le\Delta_g B_q$.
At a cut,
\begin{align*}
 \langle\tilde g,z-y_*\rangle+f_*-t
 &\ge h+\frac{f(q)-F}{\theta}-\Delta_g B_q\\
 &\ge \frac h2+\frac{\|\tilde g\|^2}{4L\theta}
                 -\frac{\Delta_g^2}{2L\theta}-\Delta_g B_q
 \ge \|\tilde g\|\sqrt{A/(2L)}-\frac{\delta}{4}.
\end{align*}
Adding $\delta/2$ gives the required margin in
Proposition~\ref{ext:general}. There are $n+1$ values for the
differences and one for the trial point. The same stage guarantee
allows the smooth strong-convexity restarts without changing their
iteration count.
\end{proof}

This gives $O(nK)$ values for $1\le K\le n$ and
$O(n^2\log(1+K/n))$ for $K\ge n$. In their stated accuracy range,
\citet{extDorn26} prove a randomized lower bound of order
$n\min\{n,K\}$, with an additional cap $\sqrt{L/\mu}$ inside the minimum
for prescribed strong convexity. Thus for smooth convex objectives the
high-accuracy comparison leaves a factor of order $\log(1+K/n)$ when $K\ge n$. The proof requires arbitrarily small difference steps
and exact values. For nonsmooth objectives a coordinate difference vector
can fail even at a minimizer. For example, on the unit ball,
$f(u)=\max\{0,u_1,u_2\}$ has forward differences $(1,1)$ at zero,
which violate the subgradient inequality at $(1,1)/\sqrt2$ for
$\tau<1/\sqrt2$. Whether $O(n(1+C_n((GD/\delta)^2)))$ exact values
suffice for the Lipschitz class remains a separate question.

\section{Numerical experiments}\label{app:experiments}

\subsection{Long steps and the cost of a call}

The theory counts every maintenance step. The experiments count oracle
calls and include all intervening work when measuring time. They use a
long-step variant whose potential can decrease. The measurements therefore
describe the behavior of this implementation. They do not test monotonicity
under the theoretical parameter choices.

In the long-step runs, $c=1$, $\nu=c/4$, $w=4$, $\beta=0.05$, and the numerator
of the ridge parameter is $1$. The insertion distance is half the width
$\|a\|_{\widehat H^{-1}}$. Before the next oracle call, reset each
reference with $|\log(r_i/s_i)|>0.7$ to the current slack and process the
eligible deletions. Use Newton steps with line search and conjugate gradients
preconditioned by the reference inverse, including the additional rank-one
term for the level coordinate. Recompute the inverse after every $2d$
rank-one updates to limit roundoff. In smooth runs the cap decrement on a
descent is $\min\{d_0,h/2\}$.

Each instance was run once, with fixed seeds for the random instances,
using Python, NumPy and SciPy in double precision on two processor cores.
Known optimal values were used for stopping and evaluation only.
In the figures, the curve labeled \emph{this paper} denotes the long-step
variant. The plot labels $M,R,\varepsilon$ correspond to $G,D,\delta$.

\subsection{Lipschitz objectives and certificates}

A two-dimensional example illustrates what the call count omits. For
$f(x)=|x_1-0.55|+2|x_2+0.35|$ on the unit disk, the fifth center lay
outside the disk. A domain cut there required no oracle call. After the
first few calls, deletion kept six to nine cuts active.

\begin{figure}[htbp]
 \centering
 \includegraphics[width=.83\linewidth]{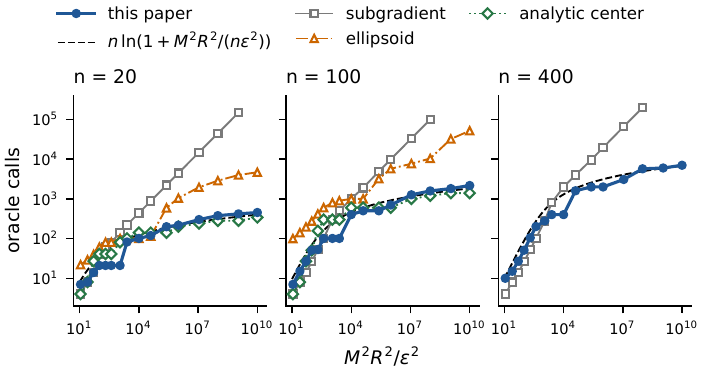}
 \caption{Calls for the hidden-vertex objective. The dashed curve gives
 $C_n(V)$. The subgradient run stops at $200{,}000$ calls. The ellipsoid
 and analytic-center baselines were run only for $n\le100$.}
 \label{exp:nonsmooth}
\end{figure}

For $G=D=1$ write $V=(GD/\delta)^2$ and let $k=\min\{n,\lceil V/4\rceil\}$.
The hidden-vertex objective is
$f(x)=\max_{i\le k}|x_i-x_{*,i}|$ with $x_{*,i}\in\{\pm1/\sqrt k\}$
on the first $k$ coordinates and zeros elsewhere. In 48 runs at
$n=20,100,400$ and sixteen tolerances between $0.3$ and $10^{-5}$, the
ratio of calls to $C_n(V)$ ranged from $0.26$ to $1.23$
(Figure~\ref{exp:nonsmooth}). At $\delta=0.1$ the count was $51$ for
both $n=100$ and $400$. The analytic-center baseline starts from
$[-D,D]^n$ and retains all cuts. It required fewer calls at high
precision on this family (Table~\ref{exp:hidden}).

\begin{table}[htbp]
 \centering
 \caption{Calls on the hidden-vertex objective for $n=100$. The profile
 is rounded to the nearest integer. The normalized subgradient step
 has length $\delta/G$.}
 \label{exp:hidden}
 \small
 \begin{tabular}{@{}rrrrrr@{}}
 \toprule
 $\delta$ & $C_n(V)$ & Long steps & Analytic center & Ellipsoid & Subgradient\\
 \midrule
 $10^{-1}$ & 69 & 51 & 51 & 276 & 26\\
 $5\cdot10^{-2}$ &161 &101 &301 &601 &101\\
 $10^{-2}$ &462 &401 &601 &1,001 &1,001\\
 $10^{-3}$ &921 &702 &601 &5,733 &9,901\\
 $10^{-4}$ &1,382 &1,589 &1,201 &10,429 &99,901\\
 $10^{-5}$ &1,842 &2,172 &1,401 &52,003 &$>200{,}000$\\
 \bottomrule
 \end{tabular}
\end{table}

Two additional tests used the maximum of 150 affine functions in
dimension 50 and $\|B(x-x_*)\|_1$ with $B\in\mathbb R^{200\times100}$,
both with $G=D=1$. The long-step variant reached error $10^{-6}$ in
$1{,}400$ and $3{,}377$ calls, respectively, compared with $941$ and
$2{,}014$ for the analytic-center method. Each call required on average
$1.4$--$1.8$ reference resets, $0.8$ deletions, $6.5$ Newton steps and
$16$--$18$ conjugate-gradient steps. The number of active cuts settled
between $4n$ and $5n$.

\begin{figure}[htbp]
 \centering
 \includegraphics[width=.83\linewidth]{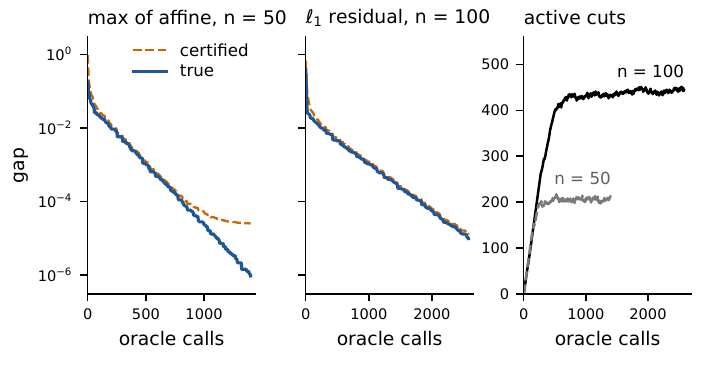}
 \caption{Certified and true gaps for the maximum of affine functions
 (left) and the $\ell_1$ residual (middle), with targets $10^{-6}$
 and $10^{-5}$, respectively. The right panel tracks active cuts.}
 \label{exp:certificate}
\end{figure}

The median ratio of the certified gap from
Proposition~\ref{ext:certificate} to the true gap was $1.33$ and $1.16$,
respectively. On the first instance the certificate stalled near
$2.5\cdot10^{-5}$ as the true gap fell to $10^{-6}$
(Figure~\ref{exp:certificate}). This illustrates why a stopping rule based
solely on the certificate may require additional calls.

\subsection{Smooth objectives}

\begin{figure}[htbp]
 \centering
 \includegraphics[width=.83\linewidth]{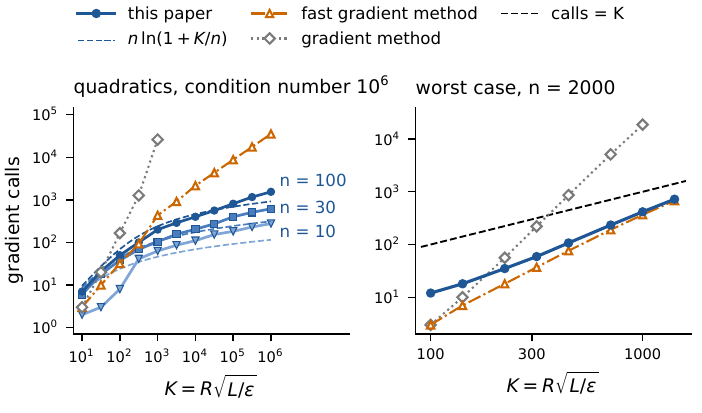}
 \caption{Gradient calls on quadratics with condition number $10^6$
 (left, with baselines for $n=100$) and on a high-dimensional test
 quadratic (right). The gradient method was capped at $60{,}000$ calls.}
 \label{exp:smooth}
\end{figure}

For the smooth runs the stopping test used the smaller of $F$ and
the best queried value. On quadratics of condition number $10^6$ the
ratio of gradient calls to $C_n(K)$ ranged from $0.2$ to $2.4$ over
$10\le K\le10^6$. At $n=100$ and $K=10^6$ the lifted method used
$1{,}545$ calls and the fast gradient method used $35{,}435$. In
dimension $2{,}000$ on the test quadratic for acceleration,
the counts at $K=1{,}414$ were much closer, $722$ and $678$
(Figure~\ref{exp:smooth}).

At $n=30$ and $\delta=10^{-8}LD^2$, $38$ of the $203$ problem steps
lowered the cap and $165$ inserted a cut. The weight $\theta$ fell from
near $1$ to about $0.2$, and the smallest observed ratio $h/\delta$
was at least $7.3$. At $\delta=10^{-4}LD^2$ the ratio stayed above
$4.5$. These two observations motivate the conditional error analysis in
Proposition~\ref{ext:smooth-error}.

The logistic regression test used the scikit-learn breast cancer dataset
with $569$ samples, $30$ standardized features and an intercept. With
$\mu=10^{-6}$, $L=3.32$ and $D=65.4$, the lifted method took $152$,
$445$ and $868$ calls at errors $10^{-4}$, $10^{-7}$ and $10^{-10}$.
Fast gradient reached the first target in $4{,}331$ calls and had error
$1.7\cdot10^{-7}$ after $20{,}000$ calls. The version using $\mu$ took
$7{,}365$ and $14{,}035$ calls to reach the first two targets.

\subsection{Time and local checks}

\begin{figure}[htbp]
 \centering
 \includegraphics[width=.83\linewidth]{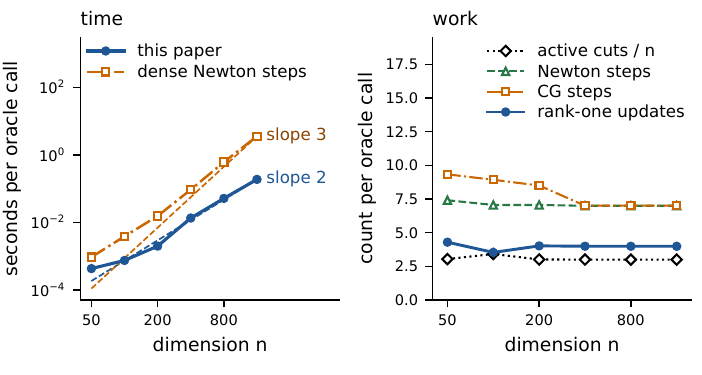}
 \caption{Time per oracle call and work in steady state. The dashed
 lines give slopes two and three. CG denotes conjugate gradients.}
 \label{exp:cost}
\end{figure}

For the timing test, $k=n$ in the hidden-vertex objective. Measurements
began after $4n$ warm-up calls. The baseline factorizes the Hessian at
every Newton step. The two least-squares slopes of log time against
log dimension over $200\le n\le1{,}600$ were $2.2$ and $2.6$,
respectively, for the reference and dense implementations. At the
largest dimension the observed time ratio was about $19$
(Table~\ref{exp:time} and Figure~\ref{exp:cost}).
These slopes depend on the range of sizes and the implementation.
The measured runs did not use the scheduled inverse algorithm.

\begin{table}[htbp]
 \centering
 \caption{Steady-state measurements for $k=n$. Updates are counted per
 call. Times are seconds per call, including maintenance.}
 \label{exp:time}
 \small
 \begin{tabular}{@{}rrrrr@{}}
 \toprule
 $n$ & Active cuts & Rank-one updates & Reference inverse & Dense Newton\\
 \midrule
 50 & 152 & 4.3 & 0.00043 & 0.00093\\
 100 &342 &3.5 &0.00074 &0.0039\\
 200 &602 &4.0 &0.0020 &0.015\\
 400 &1,201 &4.0 &0.013 &0.093\\
 800 &2,401 &4.0 &0.051 &0.61\\
 1,600 &4,801 &4.0 &0.19 &3.56\\
 \bottomrule
 \end{tabular}
\end{table}

\paragraph{Independent local checks.}
Separate tests used 110 decimal digits in \texttt{mpmath}, dimensions
$2$ through $12$, and seed $24685139$. They recomputed dense inverses
and determinants directly. All $231$ reference edits met the gain
estimate, including ties and log discrepancies up to $2{,}000$ in
magnitude, with $c\in\{10^{-10},0.001,0.005\}$. Only the first value
enters the complexity theorem. For finite differences each coordinate
was scaled so that a unit displacement changed no slack by more than
its value. With step $10^{-14}$ the errors divided by the larger of one
and the analytic derivative magnitude were below $6\cdot10^{-29}$ for
$1{,}617$ first derivatives and $5\cdot10^{-28}$ for $7{,}623$ second
derivatives. The gradient identities and local tangent inequalities
held for $99$ insertion and deletion pairs. Among $500$ quadratic
objectives, $169$ cap decreases and $331$ cuts satisfied the descent
and margin tests. Two inverse schedules of $400$ slots in dimension
six used tolerance factors $1+\tau/(j+1)$ for $\tau=0.25$ and $0.004$.
Both met the inverse and schedule checks, with $594$ repairs for the
tighter tolerance. These checks cover individual calculations. They
provide no estimate of the end-to-end running time at the theoretical
constants.

\section{Scope of the formal checks}\label{app:verification}

We formalized all five query lower bounds of Theorem~\ref{thm:lower} and
the matching deterministic upper bounds in Lean~4, allowing unrestricted
computation between calls. Our companion technical report, \emph{Oracle
Query Complexity across Dimensions in Lean}, explains the proofs.
Section~9 of the report identifies the Lean declarations for each bound.

\paragraph{Query model.}
For each row of Table~\ref{tab:profiles} Lean checks the strategy,
legality of calls, output and query count. On each fixed instance, success
is measurable and cost integrable over tapes. Minimization requires
almost surely finite executions. Separation allows zero cost on failures.
The formal upper bounds do not impose joint measurability across inputs.
The theorems in \texttt{Feasibility.Minimax} take the infimum over
expected budgets in the lower-bound families.

\paragraph{Alternative proofs.}
The upper bound keeps all cuts and chooses a point whose potential lies
within $10^{-12}$ of the infimum. Convexity along a short segment gives
uniform progress on the next domain. The lower bound uses a disclosure
tree, exact replies and averaging over independent tapes, with positive
smoothing for Lipschitz objectives and a compact quadratic perturbation
for bounded condition numbers. Lean also covers nearly equal curvatures,
exact balls, the containing box, inexact subgradients, stochastic batches
and exact values in the unrestricted query model. For inexact smooth
replies the report gives a sufficient tolerance in public parameters.

\paragraph{Arithmetic.}
For Section~\ref{sec:method}, Lean checks the four edits, recentering and
cumulative comparison for admissible histories. The full execution and
matrix update cost in Theorem~\ref{thm:upper} remain to be formalized.
For fixed ball oracles returning full halfspaces, Lean proves
$n^2\log(R/r)\le386W$ for $n\ge600$ and $R\ge3r$, where $W$ bounds
expected $T+nQ$ and success is at least $2/3$ per input.
Lean covers only parts of the arguments in Section~\ref{sec:arithmetic}.
The online upper bounds with free preprocessing and the experiments
are outside the verification.

\paragraph{Audit.}
The transitive axiom check in Lean~4.19.0 found only \texttt{propext},
\texttt{Quot.sound} and \texttt{Classical.choice}.
After this paper appears on arXiv, we will publish the Lean project and
build log on GitHub. The repository will also include the report
at \texttt{paper/companion.pdf} and its \LaTeX{} sources.
\par\noindent\url{https://github.com/krammnic/oracle-complexity-lean}

\end{document}